\documentclass[11pt,reqno]{amsart}
\usepackage[margin=1in]{geometry}
\usepackage[T1]{fontenc}
\usepackage{lmodern,amsmath,amssymb,mathrsfs}
\usepackage{xcolor,needspace}
\usepackage[expansion=false]{microtype}
\usepackage[hidelinks,pdfauthor={Matthew J. Colbrook},pdftitle={Harmonic spheres and singularities of critical wave maps}]{hyperref}
\numberwithin{equation}{section}
\newtheorem{theorem}{Theorem}[section]
\newtheorem{proposition}[theorem]{Proposition}
\newtheorem{lemma}[theorem]{Lemma}
\newtheorem{corollary}[theorem]{Corollary}
\theoremstyle{definition}

\theoremstyle{remark}
\newtheorem{remark}{Remark}[section]
\newcommand{\doilink}[1]{\href{https://doi.org/#1}{doi:\nolinkurl{#1}}}

\title[Harmonic spheres and critical wave maps]{Harmonic spheres and singularities of critical wave maps}
\author{Matthew J. Colbrook}
\address{Centre for Mathematical Sciences, University of Cambridge, Wilberforce Road, Cambridge CB3 0WA, United Kingdom}
\email{m.colbrook@damtp.cam.ac.uk}
\date{\today}

\begin{document}

\begin{abstract}
In the energy-critical case of two space dimensions, Sterbenz and Tataru proved that finite-time blow-up for wave maps into a closed Riemannian manifold requires a nonconstant harmonic two-sphere in the target. We prove the converse for every closed Riemannian surface and three-manifold, and for a residual set of \(C^\infty\) metrics on each higher-dimensional closed manifold. For closed targets of arbitrary dimension we construct wave maps concentrating on a prescribed immersed minimal sphere at scale \(e^{-1/(T-t)}\) as \(t\) approaches the first singular time \(T\). The initial data equal \((p,0)\) outside a compact set. We assume neither symmetry nor stability. It suffices that the two translations span the \(L^2\) kernel of the planar Jacobi operator. On the sphere, zero may have arbitrarily large multiplicity. In dimension three we use mean curvature flow and Hahn--Banach separation to characterise global regularity by first-order linear inequalities on the universal cover. Examples on tori show that this criterion fails in every higher dimension. For every metric of area \(A\) on \(S^2\), the infimum of blow-up energies in degree \(d\) is \(|d|A\) for \(d\ne0\) and \(2A\) for \(d=0\), even at zero momentum.\vspace{-8mm}
\end{abstract}
\maketitle
\setcounter{tocdepth}{1}
\tableofcontents\vspace{-6mm}

\section{Introduction}\label{sec:intro}

A central problem in the theory of wave maps is to characterise the Riemannian targets for which all smooth initial data give rise to global smooth solutions. In \(n\) space dimensions the rescaling \(u(t,x)\mapsto u(t/\lambda,x/\lambda)\) multiplies the energy by \(\lambda^{n-2}\). Thus two is the unique space dimension in which the energy is invariant under scaling. In this critical dimension, Krieger and Schlag \cite[Theorem~1.1]{KS} proved global regularity at arbitrary energy for hyperbolic Riemann surfaces. Every harmonic map from \(S^2\) into such a surface lifts to the hyperbolic plane and hence is constant.

More generally, it is conjectured that, for a closed Riemannian target \(M\), finite-time blow-up occurs for some smooth initial data if and only if \(M\) admits a nonconstant harmonic map \(S^2\to M\). We prove this conjecture for every closed Riemannian surface and three-manifold, and for a residual set of smooth metrics on each closed manifold of dimension at least four.

%At the outset of their monograph, Krieger and Schlag \cite[\S1.1]{KS} asked which Riemannian targets give rise to global smooth solutions of the wave map equation for all smooth initial data. In \(n\) space dimensions the rescaling \(u(t,x)\mapsto u(t/\lambda,x/\lambda)\) multiplies the energy by \(\lambda^{n-2}\). Thus two is the only space dimension in which the energy is invariant under scaling. Krieger and Schlag devoted their monograph to this critical case, proving global regularity for hyperbolic Riemann surfaces. We answer their question in the same dimension for every closed Riemannian surface or three-manifold \(M\). Finite-time blow-up occurs for some smooth data if and only if \(M\) admits a nonconstant harmonic map \(S^2\to M\). The same equivalence holds for a residual set of metrics on each closed manifold of dimension at least four.

Sterbenz and Tataru proved necessity for closed targets of any dimension. At a finite-time singularity, their energy-dispersion estimate \cite[Theorem~1.3]{STdisp} and bubbling dichotomy \cite[Theorem~1.3]{ST} give a sequence of spacetime rescalings converging strongly in \(H^1_{\mathrm{loc}}\) to a Lorentz transform of a nonconstant finite-energy harmonic map \(\mathbb R^2\to M\). The underlying harmonic map extends across infinity by the removable singularity theorem of Sacks and Uhlenbeck \cite[Theorem~3.6]{SU}.

We prove the converse in the cases above without any symmetry assumption on the target. Let \(Q\) be a conformally parametrised immersed minimal sphere in a closed target of any dimension. If the two translations span the \(L^2\) kernel of the planar Jacobi operator in some stereographic coordinates, we can prescribe \(Q\) as the blow-up profile. The sphere may be unstable and may admit normal Jacobi fields. With a suitable choice of origin we construct a smooth wave map \(u\) for which \(u(t,e^{-1/t}\,\cdot)\) converges to \(Q\) in \(C^1_{\mathrm{loc}}(\mathbb R^2)\) as the time \(t\) to blow-up tends to zero, without passing to a subsequence.

Let \((M,g)\) be a closed connected Riemannian manifold and \(I\subset\mathbb R\) an interval. A wave map \(u:I\times\mathbb R^2\to M\) satisfies
\begin{equation}\label{eq:wave}
 D_t\partial_tu=\tau_x(u),\qquad
 \tau_x(u)=D_1\partial_1u+D_2\partial_2u ,
\end{equation}
where \(D\) is the pullback by \(u\) of the Levi-Civita connection of \(g\). For the Cauchy problem we take \(0\in I\) and prescribe \(u(0,\cdot)=u_0\) and \(\partial_tu(0,\cdot)=u_1\), where \(u_0:\mathbb R^2\to M\) is a smooth map and \(u_1\) is a smooth section of \(u_0^*TM\). By finite speed of propagation it suffices to consider data equal to \((p,0)\) outside a compact set for some \(p\in M\). Indeed, given a disc, choose a smooth compactly supported cutoff \(\chi\) equal to one on the disc. With \(\phi(x)=\chi(x)x\), the data \((u_0\circ\phi,\chi(u_1\circ\phi))\) agree with the original data there.

\begin{theorem}[Classification]\label{thm:classification}
Let \(M\) be a closed connected manifold. For a smooth Riemannian metric \(g\) on \(M\), consider the following two conditions.
\begin{enumerate}
\item[\textup{(a)}] Every smooth datum for \eqref{eq:wave} with constant position and zero velocity outside a compact set gives rise to a global smooth solution.
\item[\textup{(b)}] Every harmonic map \(S^2\to(M,g)\) is constant.
\end{enumerate}
If \(\dim M=2\) or \(3\), then \textup{(a)} and \textup{(b)} are equivalent for every smooth metric \(g\). For a surface they are also equivalent to \(\chi(M)\le0\).

If \(\dim M\ge4\), there is a residual subset \(\mathcal R_M\) of the space of smooth Riemannian metrics on \(M\), in the \(C^\infty\) topology, such that \textup{(a)} and \textup{(b)} are equivalent for every \(g\in\mathcal R_M\).
\end{theorem}

We may take \(\mathcal R_M\) to be a countable intersection of open dense sets. Whether \textup{(a)} implies \textup{(b)} for every metric in dimensions four and above remains open.

Following Tataru \cite{KTV}, we call \(M\) focusing if it admits a nonconstant finite-energy harmonic map from \(\mathbb R^2\), and defocusing otherwise. In target dimensions two and three, blow-up is possible precisely for focusing targets. By Sacks and Uhlenbeck \cite[Theorem~5.8]{SU}, every defocusing target is aspherical, i.e., has contractible universal cover.

\subsection*{Concentration on a harmonic sphere}
Suppose that \(M\) admits a nonconstant harmonic sphere. It may have branch points, and even an immersion need not satisfy the kernel condition given below. For Theorem~\ref{thm:classification} we need only find one immersion which does. In dimension three we deduce this condition from a bound on the Morse index of a suitable sphere in a finite cover.

In stereographic coordinates a nonconstant harmonic sphere \(Q\) gives stationary wave maps \(Q(x/\lambda)\) of equal Dirichlet energy. Their energy densities concentrate at the origin as \(\lambda\downarrow0\). To realise this concentration in finite time along a single solution we must correct \(Q(x/\lambda(t))\). Its spatial tension vanishes but its covariant acceleration need not.

A wave map into a minimal sphere need not solve the ambient equation. If \(A\) is the second fundamental form, the normal component of the ambient equation requires
\[
  A(u_t,u_t)=A(u_{x_1},u_{x_1})+A(u_{x_2},u_{x_2}).
\]
If the sphere is totally geodesic, \(A=0\). For a minimal sphere, the right-hand side vanishes when \(u(t,\cdot)\) is conformal, as it is for \(Q(x/\lambda(t))\). The velocity term can still be nonzero.

Let \(Q:S^2\to(N,g)\) be a conformal harmonic immersion with \(N\) closed. The kernel \(\mathcal K(Q)\) of the Dirichlet energy Hessian consists of the smooth Jacobi fields along \(Q\). Denote by \(\mathcal K_j(Q,P_\infty)\) those vanishing to order at least \(j\) at \(P_\infty\in S^2\). In stereographic coordinates \(y\) with pole \(P_\infty\), the translation fields \(Q_i=dQ(\partial_{y_i})\), \(i=1,2\), vanish to second order there. We assume that
\begin{equation}\label{eq:pole-condition}
   \mathcal K_2(Q,P_\infty)=\operatorname{span}_{\mathbb R}\{Q_1,Q_2\}.
\end{equation}

In the coordinate \(v=1/(y_1+iy_2)\), \(dy=|v|^{-4}\,d^2v\). Thus a smooth field on \(S^2\) lies in \(L^2(\mathbb R^2,dy)\) precisely when its value and first derivatives vanish at the pole. The planar Jacobi operator \(H=-D\tau_y(Q)\), the negative linearisation of the tension field, has \(L^2\) kernel \(\mathcal K_2(Q,P_\infty)\) (Proposition~\ref{geo:jets}). Hence \eqref{eq:pole-condition} says that zero is a double eigenvalue at the bottom of the essential spectrum \([0,\infty)\).

\Needspace{12\baselineskip}
\begin{theorem}[Concentration on a minimal sphere]\label{thm:collapse}
Let \(N\) be a closed Riemannian manifold and let \(Q:S^2\to N\) be a conformal harmonic immersion satisfying \eqref{eq:pole-condition} at \(P_\infty\). Translate the stereographic coordinates \(y\) with pole \(P_\infty\) so that the area measure induced by \(Q\) has centroid zero. For some \(t_0>0\) there is a smooth wave map \(u:(0,t_0]\times\mathbb R^2\to N\) such that
\begin{equation}\label{eq:limiting-bubble}
 u\bigl(t,e^{-1/t} y\bigr)\longrightarrow Q(y)
        \quad\text{in }C^1_{\mathrm{loc}}(\mathbb R^2)
        \quad\text{as }t\downarrow0 .
\end{equation}
The data \((u(t_0,\cdot),-\partial_tu(t_0,\cdot))\) equal \((Q(P_\infty),0)\) outside a compact set and have maximal forward lifespan \(t_0\). In particular, the conclusion holds for every conformal parametrisation of an embedded two-sided minimal sphere of Morse index at most one in a closed oriented Riemannian three-manifold.
\end{theorem}

Here \(t\) is the time remaining before blow-up. Since \(Q\) is an immersion, \eqref{eq:limiting-bubble} gives \(|\partial_{x_i}u(t,0)|\sim e^{1/t}|Q_i(0)|\) as \(t\downarrow0\) for \(i=1,2\). The first correction to the shrinking sphere requires us to solve \(HU=G\) with \(U=O(|y|\log |y|)\) at infinity, where \(G=y_1Q_1+y_2Q_2\) is the dilation field. Although \(HG=0\), \(G\notin L^2(\mathbb R^2,dy)\). Indeed, as \(|y|\to\infty\), \(|G(y)|\asymp |y|^{-1}\) whereas \(|Q_i(y)|\asymp |y|^{-2}\). Green's formula and conformality give the two necessary conditions
\[
  0=\int_{\mathbb R^2}\langle G,Q_i\rangle_g\,dy
   =\int_{\mathbb R^2}y_i\,dA_{Q^*g},\qquad i=1,2.
\]
Thus the origin must be the centroid of the induced area measure.

There are several cases where we use Theorem~\ref{thm:collapse} in this paper:
\begin{itemize}
 \item For a two-sided minimal sphere in a three-manifold, the normal component \(f\) of an energy Jacobi field satisfies \(Lf=0\), where \(L\) is the scalar Jacobi operator for area. If the index is at most one, a nonzero \(f\) is a first or second eigenfunction. A first eigenfunction has one sign and a second has exactly two nodal domains. A zero at which the gradient also vanishes would give at least three nodal domains on \(S^2\). Hence every field in \(\mathcal K_2(Q,P_\infty)\) is tangential and comes from a conformal reparametrisation. This proves \eqref{eq:pole-condition} even when normal Jacobi fields exist (Proposition~\ref{geo:jets}).
\item If a three-manifold \(M\) admits a nonconstant harmonic sphere, Proposition~\ref{geo:reduction} gives an embedded minimal sphere of index at most one in an oriented finite cover. We apply Theorem~\ref{thm:collapse} in the cover and project the wave map to \(M\). Since the projection is a local isometry, the limiting profile remains nonconstant.
\item Suppose now that \(\dim M\ge4\) and the metric is generic. If \(M\) admits a nonconstant harmonic sphere, we can choose an immersed one whose only Jacobi fields arise from M\"obius transformations (Lemma~\ref{lem:hd-choose}).
	\item Condition~\eqref{eq:pole-condition} allows \(\dim_{\mathbb R}\mathcal K(Q)\) to be arbitrarily large. Consider, for example, a projective line in \(\mathbb{CP}^n\). For any K\"ahler metric on \(\mathbb{CP}^n\), zero is an eigenvalue of multiplicity \(4n+2\) on the sphere and two on the plane. More generally, we obtain finite-time blow-up for every K\"ahler metric on a smooth uniruled complex projective manifold and every hyperk\"ahler metric on a K3 surface (Corollary~\ref{cor:kahler}).
\end{itemize}

\subsection*{A metric criterion in dimension three}
For a closed surface \(M\), the criterion \(\chi(M)\le0\) in Theorem~\ref{thm:classification} is purely topological. In dimension three, we can destroy global regularity by changing the metric in an arbitrarily small ball. For example, every harmonic sphere in the flat three-torus lifts to a harmonic map into \(\mathbb R^3\) and is therefore constant. However, by making the metric a product near the boundary of a smaller concentric ball, we obtain a totally geodesic sphere. Thus the same aspherical manifold admits both focusing and defocusing metrics.

For any closed three-manifold we can replace the nonlinear elliptic problem in condition~\textup{(b)} of Theorem~\ref{thm:classification} by first-order linear inequalities on the universal cover.

\begin{corollary}[A first-order metric criterion]\label{cor:planes}
Let \(\widetilde M\) be the Riemannian universal cover of a closed connected three-manifold \((M,g)\). Then \(M\) has the global regularity property of Theorem~\ref{thm:classification} if and only if for every compact \(K\subset\widetilde M\) there is a compactly supported smooth vector field \(X\) on \(\widetilde M\) such that
\[
 \operatorname{tr}_{P}(\nabla X)>0
 \quad\text{for every } x\in K \text{ and every two-plane }P\subset T_x\widetilde M .
\]
\end{corollary}

Let \(\mu_1\le\mu_2\le\mu_3\) be the eigenvalues of \(S_X=\tfrac12(\nabla X+(\nabla X)^*)\) at \(x\). For a unit normal \(\nu\) to \(P\),
\[
  \operatorname{tr}_P(\nabla X)
  =\operatorname{tr} S_X-\langle S_X\nu,\nu\rangle.
\]
Thus the condition at \(x\) reduces to \(\mu_1+\mu_2>0\). The flow of \(-X\) decreases area infinitesimally on every two-plane, even if it increases lengths in one direction. Gromov considered a single field whose flow strictly contracts hypersurface volume on every compact set \cite[\S1.2, condition \textup{[PS]}(2)]{Gromov}. Here \(X\) may depend on \(K\).

The dimension bound in Corollary~\ref{cor:planes} is sharp. The integral of the tangential divergence over a closed minimal surface vanishes, so the vector-field condition excludes every such surface in \(\widetilde M\). For each \(n\ge4\) we construct a metric on \(T^n\) whose universal cover contains a compact totally geodesic two-torus, yet every harmonic sphere in \(T^n\) is constant (Proposition~\ref{geo:sharp}). Thus global regularity holds although the vector-field condition fails.

\subsection*{Sharp energy thresholds for blow-up in each degree}
For wave maps into a two-sphere, the area of the target alone determines the blow-up threshold in every degree, even at zero momentum. Let \((S^2,g)\) be oriented, with area form \(dA_g\) and total area \(A\). Since \(u_0\) is constant outside a compact set, it extends smoothly to the one-point compactification of \(\mathbb R^2\) with degree
\[
             d=\frac{1}{A}\int_{\mathbb R^2}u_0^*dA_g.
\]
The energy \(E\) and spatial momentum \(\mathcal P=(\mathcal P_1,\mathcal P_2)\) are
\[
 \begin{aligned}
 E(u_0,u_1)&=\tfrac12\int_{\mathbb R^2} (|du_0|_g^2+|u_1|_g^2)\,dx,\qquad
 \mathcal P_j(u_0,u_1)&=-\int_{\mathbb R^2}\langle u_1,\partial_j u_0\rangle_g\,dx
       \qquad(j=1,2).
 \end{aligned}
\]
The degree, energy and momentum are conserved while the solution remains smooth. For \(d\in\mathbb Z\), let \(\mathcal E_d\) be the infimum of \(E\) over degree-\(d\) data with \(\mathcal P=0\) whose maximal smooth wave map has finite forward lifespan.

\begin{corollary}[Energy in a prescribed degree]\label{cor:degree-energy}
For every smooth metric of area \(A\) on \(S^2\),
\[
             \mathcal E_d=
             \begin{cases}|d|A,&d\ne0,\\2A,&d=0.\end{cases}
\]
The same infima hold without a momentum constraint.
\end{corollary}

For \(d\ne0\) we obtain blow-up arbitrarily close to the topological bound \(E\ge |d|A\). Equality in the degree estimate would make \(u_0\) holomorphic or antiholomorphic, hence constant since it is constant near infinity. In degree zero the threshold is twice that in degree one. If a harmonic sphere of degree \(j\ne0\) bubbles off, the bubble and the remainder carry signed areas \(jA\) and \(-jA\). Each requires at least \(|j|A\) in energy. This is the idea behind the refined threshold theorem of Lawrie and Oh \cite[Theorem~1.4]{LO}. Corollary~\ref{cor:degree-energy} shows that their bound is sharp for every smooth metric on \(S^2\), even at zero momentum.

We construct degree-one data leading to blow-up with \(E\to A\) and kinetic energy tending to zero. Hence \(\mathcal P\to0\). We cancel the momentum exactly at an energy cost of \(o(1)\) by modifying the data outside the base of the cone. Translates and reflections in disjoint discs give all other degrees.

\subsection*{Outline of the proofs}
\begin{figure}[!htb]
\centering
\small
\definecolor{proofink}{RGB}{26,58,77}
\setlength{\unitlength}{\dimexpr\linewidth/360\relax}
\setlength{\fboxsep}{3pt}
\setlength{\fboxrule}{.55pt}
\newcommand{\proofnode}[3]{%
  \begin{tabular}{@{}c@{}}
    \hyperref[#2]{\textsc{#1~\ref*{#2}}}\\
    \textcolor{black}{#3}
  \end{tabular}}
\newcommand{\proofthm}[2]{%
  \fcolorbox{proofink}{proofink!4}{\makebox[98pt]{\proofnode{Theorem}{#1}{#2}}}}
\begin{picture}(360,294)
  \color{proofink}
  \put(180,278){\makebox(0,0){\proofnode{Proposition}{geo:jets}{Jacobi fields and index}}}
  \put(158,265){\vector(-3,-1){48}}
  \put(202,265){\vector(3,-1){48}}
  \put(80,235){\makebox(0,0){\proofnode{Lemma}{flatprof:ell}{Jacobi equation}}}
  \put(280,235){\makebox(0,0){\proofnode{Lemma}{evo:align}{Modified velocity}}}
  \put(80,222){\vector(0,-1){11}}
  \put(80,198){\makebox(0,0){\proofnode{Lemma}{flatprof:exterior}{Exterior wave equation}}}
  \put(80,185){\vector(0,-1){11}}
  \put(280,222){\vector(0,-1){48}}
  \put(80,161){\makebox(0,0){\proofnode{Proposition}{flatprof:profile}{Approximate solution}}}
  \put(280,161){\makebox(0,0){\proofnode{Lemma}{evo:poly}{Propagator estimate}}}
  \put(140,161){\vector(1,0){80}}
  \put(110,148){\vector(2,-1){40}}
  \put(250,148){\vector(-2,-1){40}}
  \put(180,110){\makebox(0,0){\proofthm{thm:collapse}{Concentration}}}
  \put(48,110){\makebox(0,0){\proofnode{Corollary}{cor:kahler}{K\"ahler examples}}}
  \put(312,110){\makebox(0,0){\proofnode{Corollary}{cor:degree-energy}{Energy thresholds}}}
  \put(122,110){\vector(-1,0){26}}
  \put(238,110){\vector(1,0){26}}
  \put(235,76){\vector(2,1){40}}
  \put(180,92){\vector(0,-1){14}}
  \put(180,60){\makebox(0,0){\proofthm{thm:classification}{Classification}}}
  \put(48,60){\makebox(0,0){\proofnode{Proposition}{geo:reduction}{Three-manifolds}}}
  \put(312,60){\makebox(0,0){\proofnode{Lemma}{lem:hd-choose}{Generic metrics}}}
  \put(96,60){\vector(1,0){26}}
  \put(264,60){\vector(-1,0){26}}
  \put(72,44){\vector(3,-2){24}}
  \put(156,44){\vector(-3,-2){24}}
  \put(114,14){\makebox(0,0){\proofnode{Corollary}{cor:planes}{Metric criterion}}}
  \put(246,14){\makebox(0,0){\proofnode{Proposition}{geo:sharp}{Examples on tori}}}
  \multiput(165,14)(5,0){7}{\line(1,0){2.5}}
\end{picture}
\caption{Main dependencies. An arrow \mbox{\(A\to B\)} means that \(B\) uses \(A\) or its proof. The dashed line indicates that the dimension bound in Corollary~\ref{cor:planes} is sharp.}
\label{fig:proof-dependencies}
\end{figure}
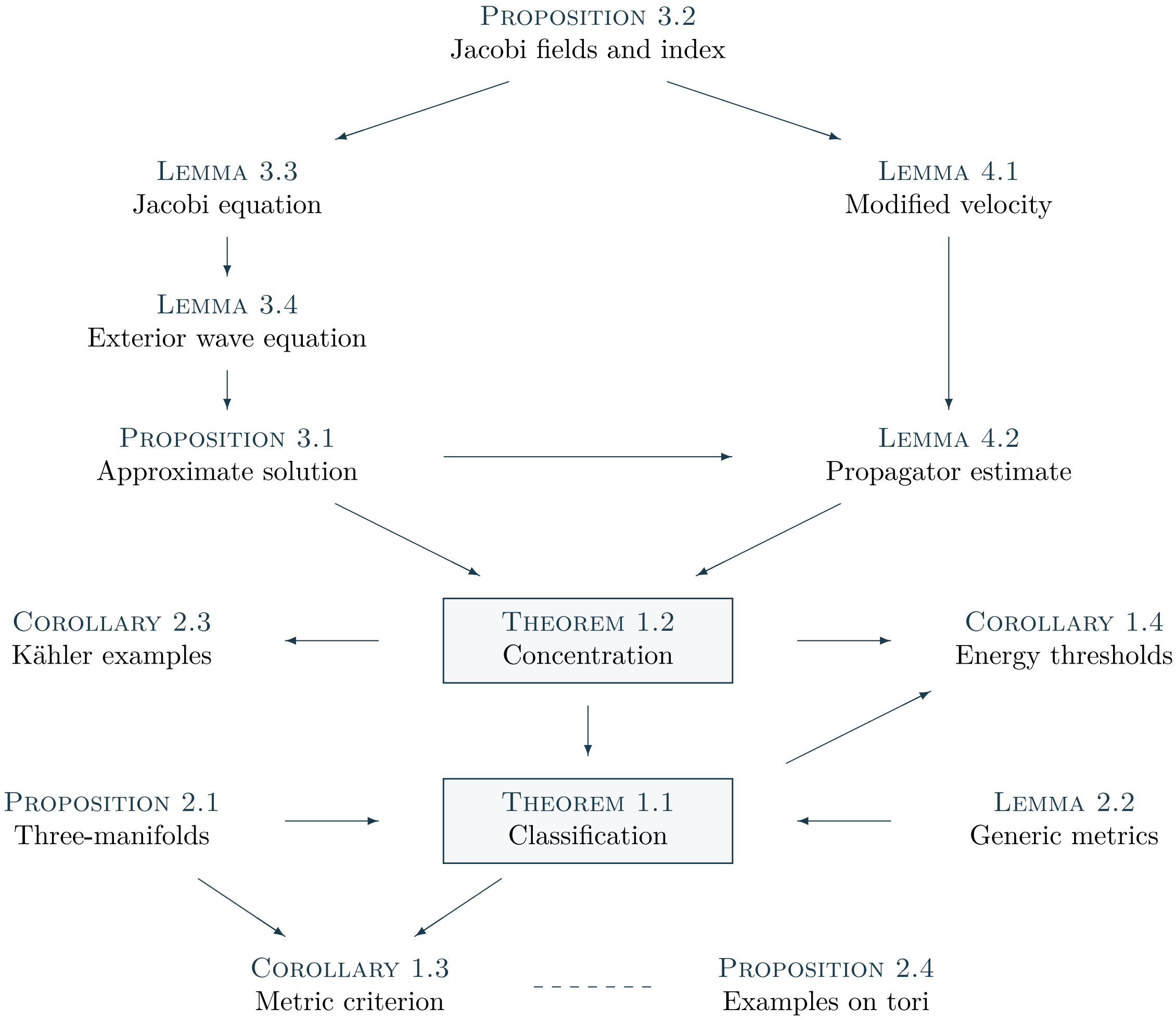

Figure~\ref{fig:proof-dependencies} shows how the results of this paper depend on one another. In Section~\ref{geo:section} we deduce Theorem~\ref{thm:classification} and its geometric consequences from Theorem~\ref{thm:collapse}, which we prove in Sections~\ref{flatprof:section} and~\ref{evo:section}.

In an aspherical three-manifold every sphere is null-homotopic, so the infimum of area in its homotopy class is zero. In a finite cover we separate the images of two lifts of a nonconstant harmonic sphere by an embedded sphere. The lifts define stationary varifolds. By avoidance the boundary flow of the separating sphere never becomes extinct, and a subsequential limit contains an embedded minimal sphere. If it is unstable, we enlarge the ball it bounds using the first eigenfunction of the area Jacobi operator. The complement \(W\) has strictly mean convex boundary and \(\partial W\) is not null-homotopic in \(W\). Area minimisation now gives a stable embedded sphere. The same argument applies to any nonzero compactly supported stationary two-varifold on the universal cover and gives Corollary~\ref{cor:planes} by Hahn--Banach separation.

In higher dimensions we factor a nonconstant harmonic sphere through a prime minimal surface. For generic metrics, Moore's theorem excludes branch points on the prime surface. Passing to the orientation double cover if necessary, we apply White's theorem to exclude normal Jacobi fields on the resulting immersion of \(S^2\).

In Section~\ref{flatprof:section} we construct an approximate solution at scale \(\lambda=e^{-1/t}\) by solving successive Jacobi equations in \(y=x/\lambda\). Centring the area measure gives compatibility in the first equation. At higher orders we add harmonic quadratics whose coefficients pair with the quadratic terms of the translation fields at the pole.

We match the expansion as \(|y|\to\infty\) to that of a solution of the exterior wave equation at \(x=0\). Even if the error vanishes to every order there, the correction need not, since Duhamel's formula involves the whole backward light cone. We cancel the Taylor terms of the correction successively by superposing plane waves. Once the terms of lower degree vanish, the next homogeneous term is harmonic. We increase the truncation orders as \(t\downarrow0\) to obtain a single approximation. On \(|x|<2t\) the defect in \eqref{eq:wave} and all its derivatives then decay faster than any power of \(\lambda\).

In Section~\ref{evo:section} we correct the approximate solution. The dimension of the negative spectral subspace of \(H\) equals the area index of the corresponding immersion. If we pass to the diagonal immersion in a product of two copies of the target, both indices double (Proposition~\ref{geo:jets}). In rescaled time \(s\), with \(s\to\infty\) as \(t\downarrow0\), each eigenvalue \(-\nu^2<0\) gives two modes \(e^{\pm\nu s}\) in the uncoupled equation. We integrate the growing mode from \(s=\infty\) and prescribe the decaying mode at a finite time.

Even on the strictly positive spectral subspace of \(H\), the Jacobi form fails to control the Dirichlet integral. Indeed, we can approximate the dilation field \(G\) in \(H^1(S^2)\) by fields in this subspace whose Jacobi energies tend to zero. On the nonnegative spectral subspace we recover coercivity in \(H^1(S^2)\) modulo \emph{all} the spherical Jacobi fields. The projected generator of dilations need not preserve their span. Thus components which the Jacobi form does not control can enter the time derivative of the energy. We modify the velocity so that the resulting dilation term preserves this span. This gives a polynomial bound for the propagator on the nonnegative spectral subspace.

Dilation couples the two spectral subspaces with a factor of order \(s^{-1}\). At zero energy we lose this factor in the estimate for the forcing of the negative modes. We therefore solve first for these modes in terms of the nonnegative component. The reverse coupling retains the factor \(s^{-1}\) needed to integrate from infinity without loss of decay.

The polynomial growth exponent depends on the number of derivatives. We first solve the nonlinear problem by contraction at a fixed Sobolev order. Since the localised defect decays faster than any power of \(s^{-1}\), we can improve the decay of the correction to any algebraic order. We then repeat the contraction at higher regularity and appeal to uniqueness at the original order.

In Section~\ref{evo:firsttime} we extend the data from the base of the cone to the plane. We show that the energy outside the cone can be made arbitrarily small. This rules out an earlier singularity elsewhere and gives the energy estimate we use in Section~\ref{sec:consequences} to prove Corollary~\ref{cor:degree-energy}.

\subsection*{Earlier work on global regularity and blow-up}

Klainerman conjectured global regularity for critical field theories under suitable geometric hypotheses \cite[p.~303, General Conjecture~(ii)]{Klainerman}. For wave maps in two space dimensions, Tataru conjectured large-data global well-posedness in the energy space for a suitable class of targets \cite[Conjecture~6(ii)]{TataruICM}. In particular, he asked whether large data can lead to blow-up for the sphere and whether solutions for hyperbolic space are always global \cite[Open Problem~6]{TataruSurvey}.

Early results include those of Shatah and Tahvildar-Zadeh \cite{STZ92,STZ94} for equivariant maps and Christodoulou and Tahvildar-Zadeh \cite{CTZ} for spherically symmetric maps. Without symmetry assumptions, Tao proved global regularity for small energy and round sphere targets \cite{TaoII}. Tataru extended the small-data theory to targets admitting a uniform isometric embedding into Euclidean space \cite{TataruRough}. At arbitrary energy, Krieger and Schlag \cite[Theorem~1.1]{KS} proved global regularity and scattering for hyperbolic Riemann surfaces. For hyperbolic spaces Tao \cite{TaoLarge} independently proved global regularity and obtained scattering estimates in the caloric gauge.

Struwe \cite{Struwe} proved that a singular corotational wave map into a surface of revolution concentrates a harmonic map along a sequence of rescalings. For corotational maps into the round sphere, C\^ote, Kenig and Merle \cite{CKM} proved scattering below the least energy of a nonconstant harmonic sphere. Sterbenz and Tataru \cite[Corollary~1.4(C)]{ST} obtained global regularity below this threshold for general compact targets.

In degree zero, Lawrie and Oh \cite[Theorem~1.1]{LO} raised the threshold to \(2A\) for any metric of area \(A\) on \(S^2\). For the round sphere, C\^ote, Kenig, Lawrie and Schlag \cite[\S3.1]{CKLS} obtained blow-up arbitrarily close to \(2A\) from above (see \cite[Remark~3]{LO}). Rodriguez \cite[Theorem~1.6]{Rodriguez} obtained blow-up at \(2A\) in the corotational energy class.

For the round sphere, Krieger, Schlag and Tataru \cite{KST} constructed charge-one waves concentrating at scale \(t^{1+\nu}\) for \(\nu>1/2\), where \(t\) is the time to blow-up. Gao and Krieger \cite{GK} extended the construction to all \(\nu>0\) in the energy class. For sufficiently small \(\nu>0\), Krieger and Miao \cite{KM} proved corotational stability and Krieger, Miao and Schlag \cite[Theorem~1.1]{KMS} proved stability modulo symmetries under small, sufficiently regular non-equivariant perturbations supported in \(|x|<t_0/2\) at \(t=t_0\). For a class of surfaces of revolution with analytic profiles, C\^arstea \cite{Carstea} obtained the same scales for \(\nu>1/2\) and Gao \cite{Gao} for all \(\nu>0\).

Rodnianski and Sterbenz \cite{RS} constructed singular waves into the round sphere from smooth \(k\)-equivariant data for \(k\ge4\). Rapha\"el and Rodnianski \cite{RR} obtained stable blow-up regimes in each equivariance class \(k\ge1\). For \(k=1\), Kim \cite[Theorem~1.2]{Kim} determined the leading constant in their blow-up law, giving the concentration scale
\[
  \lambda(t)\sim 2e^{-1}t\exp\bigl(-\sqrt{|\log t|}\bigr)
  \qquad\text{as }t\downarrow0.
\]
Also for \(k=1\), Jendrej, Lawrie and Rodriguez \cite{JLR} prescribed the radiation profile in a class of examples and determined the corresponding blow-up rate. Jeong \cite[Theorem~1.2]{Jeong} obtained a sequence of quantised blow-up rates from smooth, well-localised data.

For \(k=2\), Jendrej and Krieger \cite{JK} constructed two concentric bubbles in finite time, with inner length scale smaller than every positive power of \(t\). Krieger and Palacios \cite{KP} subsequently constructed arbitrarily long finite-time bubble trees in the same class. For \(k\ge2\), Jendrej, Yin and Zhao \cite[Theorem~1.1]{JYZ} proved that the radiation at a finite blow-up time cannot be smooth.

For round sphere targets, Grinis \cite{Grinis} proved quantisation of the time-like energy along a sequence of time slices in the Sterbenz--Tataru rescaling. The solitons account for the energy in the interior of the cone, while a dispersive remainder may concentrate on its null boundary. For maps into the round two-sphere with energy just above the ground-state energy, Duyckaerts, Jia, Kenig and Merle \cite[Theorem~1.2]{DJKM} showed that, after subtraction of a fixed remainder, the distance in energy norm to the family of travelling harmonic maps with a fixed small velocity tends to zero at finite-time blow-up. Duyckaerts, Kenig, Martel and Merle \cite{DKMM} proved continuous-time soliton resolution in the corotational class, and Jendrej and Lawrie \cite{JL} in all equivariance classes.

For a warped product \(T^2\times_f S^2\), Engelstein and Mendelson \cite[Theorem~1.7]{EngelsteinMendelson} constructed a smooth quasi-equivariant wave map with distinct limiting harmonic spheres along sequences approaching its maximal time, which may be infinite. For the solutions of Theorem~\ref{thm:collapse}, the limit in \eqref{eq:limiting-bubble} is the prescribed immersion \(Q\) along every sequence \(t\downarrow0\).

\subsection*{Acknowledgements}
I am grateful to Wilhelm Schlag for his encouragement and for
helpful discussions in the final stages of this work. Part of
this research was carried out at the Isaac Newton Institute for
Mathematical Sciences in Cambridge during the programme
\emph{Geometric spectral theory and applications}. I thank the
Institute for its hospitality and support. This work was
supported by EPSRC grant EP/Z000580/1.

\section{Geometric reduction and the classification of targets}
\label{geo:section}

We deduce Theorem~\ref{thm:classification} from Theorem~\ref{thm:collapse}.
By Sterbenz and Tataru~\cite[Corollary~1.4(A)]{ST}, finite-time blow-up
requires a nonconstant harmonic sphere in \(M\). The difficulty with
the converse is that the given sphere may have branch points or fail
to satisfy \eqref{eq:pole-condition}. We therefore seek a suitable
conformal harmonic immersion, passing if necessary to a finite cover.

\subsection{Reduction to an embedded sphere}
Let \((M,g)\) be a closed Riemannian three-manifold. We equip each cover
\(\pi:N\to M\) with the pullback metric \(\pi^*g\). Since \(\pi\) is a
local isometry, a wave map into \(N\) projects to a wave map into \(M\)
with the same energy density. An embedded minimal two-sphere in
an orientable three-manifold is two-sided. Its Morse index is the
maximal dimension of a space of normal variations on which the
second variation of area is negative definite. We call the sphere
stable if its index is zero.

\begin{proposition}\label{geo:reduction}
A closed connected Riemannian three-manifold \(M\) admits a nonconstant
harmonic two-sphere if and only if an orientable finite cover contains an
embedded minimal two-sphere of index at most one. When \(M\) is aspherical
or \(\pi_2(M)\ne0\), the sphere in the cover can be chosen stable.
\end{proposition}

\begin{proof}
A conformal parametrisation of a minimal sphere in a cover projects to
a nonconstant harmonic sphere in \(M\). For the converse we may assume
that \(M\) is oriented, since every harmonic sphere lifts to the
orientation cover. Let \(\widetilde M\) denote the universal cover of \(M\).

If \(\pi_2(M)\ne0\), the geometric sphere theorem of Meeks and Yau
\cite{g:MY} gives a map \(f:S^2\to M\) of least area among all
homotopically nontrivial maps. Either \(f\) is an embedding or it
covers an embedded projective plane \(P\) twice
\cite[Theorem~33(1),(3)]{g:Meeks}. In the latter case a closed tubular
neighbourhood of \(P\) is a twisted interval bundle with boundary
\(S^2\). Hence \(\pi_1(P)=\mathbb Z/2\) is a free factor of \(\pi_1(M)\)
by van Kampen. The double cover associated with the projection onto
this factor restricts to the universal cover of \(P\), so \(f\) lifts
to an embedding. In either case the embedded minimal sphere is stable,
since small variations project to maps homotopic to \(f\).

If \(\pi_1(M)\) is finite, then \(\widetilde M\) is diffeomorphic to
\(S^3\) \cite{g:MT}. The Simon--Smith min--max
construction \cite{g:Smith} and the index bound of Marques and Neves
\cite[Theorem~1.2 and Simon--Smith variant~1.3]{g:MN} give an embedded
minimal sphere of index at most one in \(\widetilde M\) with the lifted
metric (see \cite[Theorem~2.1]{g:HK}).

Suppose now that \(\pi_2(M)=0\) and \(\pi_1(M)\) is infinite.
Every sphere in every cover of \(M\) is null-homotopic, so the
infimum of the area in its homotopy class is zero. It is here that
we need the given harmonic sphere. We shall separate the images
of two lifts by an embedded sphere in a finite cover and use the
two images as barriers to prevent extinction of the separating
sphere under mean curvature flow.

By prime decomposition and the Poincar\'e theorem, \(M\) and its
connected finite covers are irreducible. Also \(\widetilde M\) is
diffeomorphic to \(\mathbb R^3\). For geometric \(M\) this follows by
excluding the models \(S^3\) and \(S^2\times\mathbb R\). Otherwise
\(M\) contains an incompressible torus by geometrisation \cite{g:MT},
and we apply Waldhausen's theorem \cite[Theorem~8.1]{g:Waldhausen}
and uniqueness of smoothing in dimension three \cite[p.~333, Corollary]{Munkres}.

Lift the harmonic sphere to \(\widetilde M\). Its Hopf differential
vanishes, so the lift is conformal away from isolated branch points
\cite[Corollary~1.7]{SU}. Counting the image with multiplicity gives a
nonzero compactly supported two-varifold \(V\), a positive Radon
measure on the bundle of unoriented tangent two-planes over
\(\widetilde M\). Under ambient deformations the first variations of
area and energy agree by conformality, since the branch points
contribute zero area. Hence \(V\) is stationary by harmonicity:
\[
  \delta V(X)=\int \operatorname{tr}_P(\nabla X)\,dV(x,P)=0
\]
for every compactly supported smooth vector field \(X\).
The rest of the proof applies to any nonzero compactly supported
stationary two-varifold on \(\widetilde M\). We shall use this in the
proof of Corollary~\ref{cor:planes}.

Choose a smoothly embedded closed ball \(B\subset\widetilde M\) containing
the spatial support of \(V\) in its interior. Since the deck group
\(\Gamma=\pi_1(M)\) is infinite and acts properly discontinuously, \(B\) and
\(\gamma B\) are disjoint for some \(\gamma\in\Gamma\). To keep
the balls disjoint in a finite cover, set \(C=B\cup\gamma B\).
Only finitely many \(\eta\in\Gamma\setminus\{1\}\) satisfy
\(\eta C\cap C\ne\varnothing\). By geometrisation and Hempel's
argument \cite{Hempel}, \(\Gamma\) is residually finite (see also
\cite[Main Theorem]{g:AF}). We can therefore choose a finite-index
normal subgroup \(\Gamma'\) containing none of these \(\eta\). Hence
\(p:\widetilde M\to N=\widetilde M/\Gamma'\) embeds \(C\).

Let \(D=p(B)\) and denote the spatial supports of \(p_\#V\) and
\((p\circ\gamma)_\#V\) by \(K_1\) and \(K_2\), respectively.
Thus \(K_1\) lies in the interior of \(D\) and \(K_2\) lies outside \(D\). Both varifolds are
stationary. Indeed, to test either first variation we lift the vector
field by the corresponding local isometry and multiply it by a smooth
compactly supported cutoff equal to one near the support of \(V\).
By White \cite[Proposition~7.7 and Theorem~7.8]{g:White}, each \(K_i\)
is a time-independent weak set flow.

Let \(D_t\) be the level-set flow of \(D\). The point of keeping both
copies is that \(D_t\) can neither disappear nor fill \(N\). Indeed,
\[
                 K_1\subset D_t\subset N\setminus K_2
                 \qquad(t\ge0).
\]
The first inclusion follows from \(K_1\subset D\) by maximality of the
level-set flow. For the second we apply avoidance \cite{g:HW} to the
initially disjoint sets \(D\) and \(K_2\). In particular, \(D_t\) is a nonempty proper closed
subset of the connected manifold \(N\), so \(\partial D_t\ne\varnothing\).

To allow for fattening of the level-set flow of \(\partial D\), we
follow the boundary of the spacetime track \(\mathcal D\) of \(D_t\),
taken relative to \(N\times[0,\infty)\). Thus \(F_t=(\partial\mathcal D)_t\)
has \(F_0=\partial D\) and contains the nonempty set \(\partial D_t\)
for every \(t>0\). Since \(\partial D\) is a smooth embedded two-sided
sphere, its boundary flow is almost regular
\cite[\S2.1, properties~(2) and~(3)]{g:MS}. Hence for almost every
\(t>0\), \(F_t\) is a smooth surface of positive area. These areas
are bounded away from zero, for otherwise the clearing-out lemma
used in the proof of \cite[Theorem~1.1]{g:MS} would give zero area
at all sufficiently large regular times. By that theorem there are
regular times \(t_j\to\infty\) at which \(F_{t_j}\) converge as
varifolds to a nonzero sum of disjoint embedded minimal surfaces
with positive integer multiplicities.

Chen \cite[Corollary~1.5]{g:Chen} showed that the genus can increase
by an arbitrarily large amount across a single singularity of an
almost regular flow. Since \(F_t\) is a boundary flow, we can apply
the genus bound of Mramor and Sun \cite[Proposition~3.7]{g:MS} for
inner and outer flows. As \(\partial D\) has genus zero, each
two-sided component of the limit has genus zero, as does the
orientable double cover of each one-sided component. Thus only spheres
and projective planes can occur. An embedded projective plane would
give an element of order two in \(\pi_1(N)\) by the van Kampen argument
above. This is impossible since \(N\) is aspherical and \(\pi_1(N)\)
is torsion-free.

Choose a sphere \(\Sigma\) in the limit. If it is stable, the proof is
complete. Suppose it is unstable. By irreducibility, \(\Sigma\) bounds
a ball in \(N\). Although \(\pi_2(N)=0\), the boundary of a ball is
homotopically nontrivial in the complement of its interior, as we
verify below. This allows us to return to area minimisation. To keep
the minimiser off the boundary we first use the instability of
\(\Sigma\) to enlarge the ball slightly.

Let \(h\) and \(A\) be the induced metric and second fundamental form
of \(\Sigma\), and let \(\nu\) be the outward unit normal. The normal
Jacobi operator \(L=-\Delta_h-(|A|_h^2+\operatorname{Ric}(\nu,\nu))\)
has a lowest eigenvalue \(\mu<0\) with an eigenfunction \(\phi>0\). For
small \(s>0\) the normal graph of \(s\phi\) bounds an enlarged closed
ball \(B_s\). Let \(\mathbf H_s\) and \(\nu_s\) be the mean curvature
vector and outward unit normal of \(\partial B_s\), respectively.
Linearising at \(\Sigma\) gives
\[
  \langle\mathbf H_s,\nu_s\rangle
       =-sL\phi+O(s^2)=-s\mu\phi+O(s^2)>0.
\]
Here the error is uniform and \(\min_\Sigma\phi>0\). Thus
\(\mathbf H_s\) points strictly into \(W=N\setminus\operatorname{int}B_s\).

Lift \(B_s\) to \(\widetilde M\cong\mathbb R^3\). The boundary of the
lifted ball has degree one about any interior point. A contraction of
\(\partial W\) in \(W\) would lift to one avoiding that point. Hence
\(\pi_2(W)\ne0\).

The geometric sphere theorem
\cite[Theorem~33(1),(3)]{g:Meeks} now gives a least-area essential
sphere in \(W\). It is embedded since \(N\) contains no embedded
projective plane. Since \(\partial W\) is strictly mean convex, the maximum
principle forces the sphere to lie in the interior of \(W\). Every
sufficiently small normal variation in \(N\) therefore stays in \(W\)
and preserves the homotopy class of the sphere. This proves stability
in \(N\).
\end{proof}

\begin{remark}[Sharpness of index bound]
The round metric on \(\mathbb{RP}^3\) shows that we may need to pass
to a cover even when \(M\) is orientable. Consider the antipodal
projection \(\pi:S^3\to\mathbb{RP}^3\) of the unit sphere. Its restriction
to an equator gives a nonconstant harmonic sphere which covers a
projective plane twice. In fact, \(\mathbb{RP}^3\) contains no embedded
minimal two-sphere. To see this, lift a minimal immersion
\(S^2\to\mathbb{RP}^3\) to \(S^3\). By the Codazzi equations and
minimality, the \((2,0)\)-part of the second fundamental form of the
lift is a holomorphic quadratic differential on \(S^2\) and hence
vanishes. The trace also vanishes, so the lift parametrises an equator.
Every equator contains antipodal pairs, so the original immersion
cannot be injective. Since \(\pi_1(\mathbb{RP}^3)=\mathbb Z/2\), the
only nontrivial connected cover is \(S^3\). On each equator
\(L=-\Delta_{S^2}-2\), with first two eigenvalues \(-2\) and \(0\). Thus the
index bound in Proposition~\ref{geo:reduction} is sharp.
\end{remark}

\subsection{A harmonic immersion for a generic metric}\label{geo:generic}

A harmonic sphere may have branch points simply because of the way
it covers its image. For example, if \(Q:S^2\to M\) is a conformal
harmonic immersion, then in stereographic coordinates
\(z\mapsto Q(z^2)\) is again harmonic and has branch points at
\(0\) and \(\infty\). We shall see that for a generic metric in
dimension at least four, every nonconstant harmonic sphere has the
same image as a conformal harmonic immersion satisfying
\eqref{eq:pole-condition}.

\begin{lemma}\label{lem:hd-choose}
Let \(M\) be a closed connected smooth manifold of dimension at least four.
There is a residual set \(\mathcal R_M\) in the \(C^\infty\) topology on its Riemannian metrics
such that every metric \(g\in\mathcal R_M\) admitting a nonconstant harmonic sphere
admits a conformal harmonic immersion \(Q:S^2\to(M,g)\) whose smooth energy
Jacobi fields are exactly the infinitesimal M\"obius reparametrisations.
In particular, \(Q\) satisfies \eqref{eq:pole-condition} at every pole.
\end{lemma}

\begin{proof}
A nonconstant harmonic sphere \(Q_0\) parametrises a branched minimal
surface since its Hopf differential vanishes. We successively factor out
conformal branched coverings of degree greater than one. Sagman's theorem
\cite[Theorem~1.1 and \S4.3]{Sagman} allows for orientation-reversing
local conformal symmetries, so the quotient may be nonorientable.
Each step reduces the energy by a factor of at least two, whereas the
area of a fixed regular patch of the image is a positive lower bound.
Thus \(Q_0=f\circ\pi\), where \(\pi:S^2\to\Sigma\) is a conformal
branched covering and \(f:\Sigma\to M\) is prime, i.e., it admits no
further such factorisation. By Riemann--Hurwitz, \(\Sigma=S^2\) if
\(\Sigma\) is orientable. Otherwise \(\pi\) lifts to the orientation
double cover, which is likewise a sphere, so \(\Sigma=\mathbb{RP}^2\).

For a generic metric on \(M\), Moore's bumpy metrics theorem
\cite{HDMoore,HDMooreCorrection} excludes branch points on prime minimal
spheres and projective planes (see also \cite[\S8]{HDMooreRevised}).
We give the details of the passage to the \(C^\infty\) topology since
the Sobolev regularity required in Moore's proof depends on the branching
orders \cite[p.~7]{HDMooreRevised}.

For either choice of \(\Sigma\), use the round metric and a fixed smooth
embedding of \(M\) into Euclidean space to define the map norms.
Let \(\mathcal U\) consist of the maps \(f\in C^1(\Sigma,M)\) with a
regular point \(p\) such that \(f^{-1}(f(p))=\{p\}\). A minimal
parametrisation is prime if and only if it belongs to \(\mathcal U\)
\cite[\S6]{HDMooreRevised}. This set is open since \(f\) embeds a small
closed disc about \(p\) and \(f(p)\) has positive distance from the
image of the complement of the disc.

To bound the branching orders by Gauss--Bonnet, we first restrict
the maps to sets compact in \(C^1\).
For \(m=1,2,\ldots\), let \(F_m\) consist of the maps \(f\) for which \(df\)
vanishes somewhere and
\[
  \|f\|_{C^{1,1/2}}\le m,\qquad
  \operatorname{dist}_{C^1}(f,\mathcal U^c)\ge 1/m.
\]
By Arzel\`a--Ascoli, \(F_m\) is compact in \(C^1\). Every prime minimal
parametrisation with a branch point belongs to some \(F_m\).

Let \(\mathcal V_m\) be the set of \(C^2\) metrics on \(M\) for which
no \(f\in F_m\) is weakly conformal and harmonic. This set is open.
Indeed, if \(g_j\to g\) in \(C^2\) and \(f_j\in F_m\) is such a map for
\(g_j\), a subsequence converges in \(C^1\) to some \(f\in F_m\).
Both conformality and the weak harmonic map equation pass to the limit.

To prove density in the \(C^\infty\) topology, fix a smooth metric
\(g_0\) and an integer \(k\ge2\). We must approximate \(g_0\) in \(C^k\)
by smooth metrics in \(\mathcal V_m\). In a small \(C^2\) neighbourhood of
\(g_0\) the sectional curvatures are bounded above by some \(\kappa>0\).
Since \(F_m\) is bounded in \(C^1\), the Dirichlet energies \(E_g(f)\)
are uniformly bounded for \(f\in F_m\) and \(g\) in this neighbourhood.

Let \(g\) be a \(C^r\) metric in this neighbourhood, where \(r\ge2\)
is an integer. If \(f\in F_m\) is weakly harmonic for \(g\), then
\(f\in C^{r,1/2}\) by successive Schauder estimates for the harmonic
map equation in local coordinates, starting from \(f\in C^{1,1/2}\).
If \(f\) is also weakly conformal, the Gauss equation and
Gauss--Bonnet give
\[
  2\pi\Big(\chi(\Sigma)+\sum_p b_p\Big)\le \kappa E_g(f),
\]
where \(b_p\) is the branching order at \(p\)
\cite[eqs.~(8) and~(11)]{HDMooreRevised}. For \(\mathbb{RP}^2\) we apply
the inequality on the orientation double cover and divide by two.
Each branch point lifts to an antipodal pair of the same order.
Hence there are only finitely many possible branch types on either
domain and on the double cover. Choose an integer \(r\ge k\) large
enough for Moore's argument to apply to \(H^r\) maps of all these
types. For the metrics we take \(s>r+\dim M/2\) sufficiently large.
Then \(H^s(M)\) embeds in \(C^r(M)\), so every weakly harmonic map
in \(F_m\) belongs to \(H^r(\Sigma,M)\) by the regularity just proved.

For \(\mathbb{RP}^2\), Moore works on the double cover and restricts
the real variations to those invariant under the antipodal map
\cite[\S8]{HDMooreRevised}. For either domain he first obtains weakly
transversal crossings for a generic metric. For each nonempty branch
type the metrics admitting a prime parametrisation of that type with
such crossings lie in the images of countably many Fredholm maps of
negative index \cite[Propositions~7.3.1, 7.3.2 and~7.4.1]{HDMooreRevised}.
By Sard--Smale we can therefore approximate \(g_0\) in \(H^s\) by metrics
in \(\mathcal V_m\). Since \(\mathcal V_m\) is open in \(C^2\), we can
in turn approximate these metrics in \(H^s\) by smooth metrics in
\(\mathcal V_m\).

By White's bumpy metrics theorem \cite[Theorem~2.1]{HDWhiteBumpy},
we can choose a countable intersection \(\mathcal W\) of open dense
sets in the \(C^\infty\) topology such that, for every \(g\in\mathcal W\),
no closed minimal immersion into \((M,g)\) has a nonzero normal
Jacobi field. This includes multiply covered immersions.

Intersect \(\mathcal W\) with the sets \(\mathcal V_m\) for both
domains and all \(m\) to obtain \(\mathcal R_M\). For \(g\in\mathcal R_M\)
and any nonconstant harmonic sphere \(Q_0=f\circ\pi\) as above,
the prime factor \(f\) is an immersion.
Take \(Q=f\) if \(\Sigma=S^2\) and \(Q=f\circ p\) otherwise, where
\(p:S^2\to\mathbb{RP}^2\) is the orientation double cover.
In the latter case White's theorem excludes normal Jacobi fields
along \(Q\) even if they do not descend to the projective plane.

It follows from the nullity formula of Ejiri and Micallef for spheres
\cite[Theorems~1.1 and~3.1]{EM} that every energy Jacobi field is
tangential, say \(J=dQ(X)\). The second variation of area in this
direction vanishes by reparametrisation invariance. Hence the
energy--area comparison \cite[eq.~(2.27)]{EM} implies that \(X\) is
a conformal vector field. Conversely, the infinitesimal M\"obius
reparametrisations are Jacobi fields by conformal invariance.

Since \(dQ\) is injective, \(J\) and \(X\) vanish to the same order.
In any complex stereographic coordinate \(z\) the coefficient of \(X\)
is \(a+bz+cz^2\), with \(a,b,c\in\mathbb C\). In the coordinate
\(v=1/z\) at the pole it becomes \(-(av^2+bv+c)\). Thus
\(J\in\mathcal K_2(Q,P_\infty)\) precisely when \(b=c=0\).
The two translations give \(Q_1\) and \(Q_2\), as required.
\end{proof}

\subsection{Deduction of the classification}\label{geo:classification}

\begin{proof}[Proof of Theorem~\ref{thm:classification}]
Every finite-energy harmonic map \(\mathbb R^2\to M\) extends across
infinity to a harmonic sphere by conformal invariance and the removable
singularity theorem of Sacks and Uhlenbeck \cite[Theorem~3.6]{SU}.
Thus \textup{(b)} implies \textup{(a)} by Sterbenz and Tataru
\cite[Corollary~1.4(A)]{ST} and time reversal.

For the converse, suppose that a finite Riemannian cover
\(\pi:N\to M\) admits an immersion \(Q\) as in Theorem~\ref{thm:collapse}.
Let \(u\) be the wave map given by that theorem. Since \(\pi\) is a
local isometry, \(\pi\circ u\) is a wave map. If \textup{(a)} holds,
the time-reversed data of \(\pi\circ u\) at \(t_0\) give a global
smooth wave map \(v\). By uniqueness,
\[
  v(t_0-t,x)=\pi(u(t,x)),\qquad 0<t\le t_0,\quad x\in\mathbb R^2.
\]
Taking \(x=e^{-1/t}y\) and letting \(t\downarrow0\) gives
\(\pi(Q(y))=v(t_0,0)\) for every \(y\in\mathbb R^2\) by
\eqref{eq:limiting-bubble}. This is impossible since \(\pi\circ Q\)
is an immersion.

Suppose first that \(M\) is a surface. Let \(\rho:\Sigma\to M\) be
the identity if \(M\) is orientable and the orientation double cover
otherwise. Equip \(\Sigma\) with the pullback metric. Every harmonic
sphere in \(M\) lifts to a harmonic sphere in \(\Sigma\). By a result
of Wood and Lemaire (see Eells and Wood \cite[Corollary~1]{EW}), the
lift is holomorphic or antiholomorphic. If \(\chi(M)\le0\), then
\(\Sigma\) has positive genus, so the lift is constant by
Riemann--Hurwitz. If \(\chi(M)>0\), uniformisation gives a conformal diffeomorphism
\(F:S^2\to\Sigma\). Then \(\rho\circ F\) is a nonconstant harmonic
sphere. Since \(F\) has zero normal bundle, it satisfies
\eqref{eq:pole-condition} at every pole by Proposition~\ref{geo:jets}.
Thus \textup{(a)} fails.

If \(\dim M=3\) and \textup{(b)} fails, Proposition~\ref{geo:reduction}
gives an oriented finite Riemannian cover of \(M\) containing an
embedded minimal sphere of index at most one. This sphere is
two-sided, so Theorem~\ref{thm:collapse} applies to any conformal
parametrisation of it. Again \textup{(a)} fails.

Finally, if \(\dim M\ge4\), take \(g\in\mathcal R_M\) as in
Lemma~\ref{lem:hd-choose}. If \textup{(b)} fails, the lemma gives a
conformal harmonic immersion satisfying \eqref{eq:pole-condition}.
Theorem~\ref{thm:collapse} then gives finite-time blow-up in \(M\).
\end{proof}

\subsection{K\"ahler targets}

Consider a projective line in \(\mathbb{CP}^n\), \(n\ge2\), equipped
with an arbitrary K\"ahler metric on \(\mathbb{CP}^n\). Varying the
line gives \(4(n-1)\) independent Jacobi fields in addition to the
six arising from M\"obius transformations. However, the normal bundle
of the line is \(\mathcal O(1)^{\oplus(n-1)}\), so no nonzero
holomorphic normal section vanishes to second order at a point.
As we shall see, this suffices for \eqref{eq:pole-condition}. The following proof reduces the spectral obstruction to an elementary observation about the multiplicity of roots of polynomials, demonstrating why our kernel condition is sufficiently flexible to handle geometrically rich families of harmonic spheres.

\begin{corollary}\label{cor:kahler}
Let \((X,g)\) be a smooth uniruled complex projective manifold with a K\"ahler
metric, or a K3 surface with a hyperk\"ahler metric. There are smooth initial
data, with constant position and zero velocity outside a compact set, for
which the wave map into \((X,g)\) blows up in finite time.
\end{corollary}

\begin{proof}
Let \(Q\colon\mathbb{CP}^1\to X\) be a holomorphic immersion with
holomorphic normal bundle \(N_Q\simeq\bigoplus_j\mathcal O(d_j)\).
We first show that \eqref{eq:pole-condition} holds if and only if
\(d_j\le1\) for all \(j\).

Let \(\omega\) be the K\"ahler form and \(F=Q^*T^{1,0}X\). The difference
\(E(u)-\int_{\mathbb{CP}^1}u^*\omega\) is a positive multiple of
\(\|\bar\partial u\|_{L^2}^2\). Since \(\omega\) is closed, the integral
is constant under variations of \(u\). At \(Q\), \(\bar\partial Q=0\)
and the linearisation of \(\bar\partial\) is
\(V\mapsto\bar\partial_F V^{1,0}\). Thus \(Q\) is harmonic and
\(V\mapsto V^{1,0}\) identifies \(\mathcal K(Q)\) with \(H^0(F)\) as
real vector spaces (see also \cite[proof of Proposition~4.2]{WoodJacobi}).

Fix \(P\in\mathbb{CP}^1\). At a zero of a section the connection term
in its covariant derivative vanishes. Hence \(\mathcal K_2(Q,P)\)
corresponds to \(H^0(F(-2P))\), the space of holomorphic sections of
\(F\) vanishing to order at least two at \(P\). Twisting the normal
bundle sequence by \(\mathcal O(-2P)\) and using
\(T^{1,0}\mathbb{CP}^1\simeq\mathcal O(2)\) gives
\[
 0\longrightarrow\mathcal O\longrightarrow F(-2P)
   \longrightarrow N_Q(-2P)\longrightarrow0.
\]
Since \(H^1(\mathbb{CP}^1,\mathcal O)=0\), every holomorphic section
of \(N_Q(-2P)\) lifts to one of \(F(-2P)\). The kernel on global
sections is \(H^0(\mathcal O)\), which corresponds to the two real
translations in stereographic coordinates with pole \(P\). Thus
\[
 \dim_{\mathbb R}\mathcal K_2(Q,P)
 =2+2\dim_{\mathbb C}H^0(N_Q(-2P))
 =2+2\sum_j\max\{d_j-1,0\}.
\]
This proves the claim.

Suppose first that \(X\) is a smooth uniruled projective manifold.
By Mok \cite[\S2.1 and \S2.4, Lemma~1]{MokCurves}, there is a
nonconstant holomorphic map \(Q\colon\mathbb{CP}^1\to X\) with
\[
 Q^*T^{1,0}X\simeq\mathcal O(2)\oplus\mathcal O(1)^{\oplus a}
                    \oplus\mathcal O^{\oplus b}.
\]
The components of \(dQ\) in the last two summands vanish since
\(\mathcal O(-1)\) and \(\mathcal O(-2)\) have no nonzero holomorphic
sections. The first component is therefore a nonzero constant, so
\(Q\) is an immersion with
\(N_Q\simeq\mathcal O(1)^{\oplus a}\oplus\mathcal O^{\oplus b}\).

For a K3 surface we keep \(g\) fixed and choose a complex structure
in its twistor family for which \(X\) contains a smooth rational curve
\(C\) \cite[proof of Corollary~4.2, p.~233]{HuybrechtsK3}. The metric
\(g\) is K\"ahler for this complex structure. Since \(K_X\) is trivial,
adjunction gives \(N_{C/X}\simeq K_C\simeq\mathcal O(-2)\).

In both cases we have a conformal harmonic immersion satisfying
\eqref{eq:pole-condition}, so Theorem~\ref{thm:collapse} applies.
\end{proof}

\subsection{Stationary varifolds on the universal cover}\label{geo:criterion}

In any dimension, the vector-field condition in Corollary~\ref{cor:planes}
fails precisely when the universal cover \(\widetilde M\) carries a
nonzero compactly supported stationary two-varifold.

\begin{proof}[Proof of Corollary~\ref{cor:planes}]
Fix a nonempty compact set \(K\subset\widetilde M\) and let
\(G=\operatorname{Gr}_2(T\widetilde M)|_K\). For a two-varifold \(V\)
supported in \(K\) and a compactly supported smooth vector field \(X\)
on \(\widetilde M\), we have
\[
  \delta V(X)=\int_G f_X\,dV,\qquad
  f_X(x,P)=\operatorname{tr}_P(\nabla X).
\]
In particular, if \(f_X>0\) on \(G\), then \(K\) supports no nonzero
stationary two-varifold.

Conversely, suppose that \(K\) supports no such varifold. White
\cite[Theorem~2.3]{g:White} bounds the mass of \(V\) by \(C_K\) times
its total first variation. In fact, we can choose a single \(X\)
such that \(V(G)\le\delta V(X)\) for all \(V\). Since \(G\) is compact, it suffices to find \(X\) with \(f_X>0\)
on \(G\) and then rescale \(X\) so that \(f_X\ge1\). If no such
\(X\) exists, the linear subspace of \(C(G,\mathbb R)\) formed by
the \(f_X\) is disjoint from the open convex cone of strictly positive
functions. By Hahn--Banach separation there is a nonzero continuous
linear functional \(\ell\)
which vanishes on this subspace and is nonnegative on the cone.
Applying this to \(f+\varepsilon\) and letting \(\varepsilon\downarrow0\)
gives \(\ell(f)\ge0\) for every \(f\ge0\). By the Riesz representation
theorem, \(\ell\) is integration against a nonzero positive measure
\(V\) on \(G\). But then
\[
  \delta V(X)=\int_G f_X\,dV=\ell(f_X)=0
\]
for every \(X\), contradicting our assumption.

Any nonconstant harmonic sphere in \(M\) lifts to \(\widetilde M\)
and induces a nonzero compactly supported stationary two-varifold
there. Conversely, in the proof of Proposition~\ref{geo:reduction}
we needed the given harmonic sphere only in the aspherical case,
and there only to obtain such a varifold. The result now follows
from Theorem~\ref{thm:classification}.
\end{proof}

\begin{proposition}[Sharpness of the vector-field criterion]\label{geo:sharp}
For each \(n\ge4\) there is a smooth metric on \(T^n\) such that \(T^n\) admits no nonconstant harmonic two-sphere and its universal cover contains a compact totally geodesic two-torus. Every smooth datum specified in Section~\ref{sec:intro} gives rise to a global smooth wave map, and the vector-field condition in Corollary~\ref{cor:planes} fails.
\end{proposition}

\begin{proof}
The product of two simple closed geodesics is a totally geodesic
torus. For this torus to lift to the universal cover, both geodesics
must be contractible. Let \(D\subset T^2\) be a smoothly embedded
closed disc with boundary \(C\). Choose a smooth metric \(g\) on \(T^2\)
which is a product in a collar of \(C\), so that \(C\) is a geodesic.
For \(T^n\) we take the Riemannian product of two copies of
\((T^2,g)\) and \(n-4\) unit circles.

With the circle coordinates fixed, \(C\times C\) lies in the simply
connected set \(D\times D\) and hence lifts to a compact totally
geodesic torus \(L\) in the universal cover of \(T^n\). The associated
two-varifold is stationary, so the first variation formula rules
out the vector field in Corollary~\ref{cor:planes} for \(K=L\).

A harmonic sphere in a Riemannian product projects to a harmonic
sphere in each factor. Both projections to \((T^2,g)\) are constant
by Lawrie and Oh \cite[Corollary~2.2]{LO}. The circle components
lift to harmonic functions on \(S^2\) and hence are also constant.
Global regularity follows from Sterbenz and Tataru
\cite[Corollary~1.4(A)]{ST}, as in the proof of
Theorem~\ref{thm:classification}.
\end{proof}

\section{An approximate solution concentrating on a minimal sphere}
\label{flatprof:section}

We begin the proof of Theorem~\ref{thm:collapse} by constructing
an approximate wave map. Let \(Q_0:S^2\to(N_0,g_0)\) be a conformal
harmonic immersion satisfying \eqref{eq:pole-condition} at the
stereographic pole \(P_\infty\). In dimension three,
Proposition~\ref{geo:jets} verifies this condition for every two-sided
immersion of area index at most one. Let \(t>0\) be the time remaining
before blow-up and set
\begin{equation}\label{flatprof:scale}
 \lambda=e^{-1/t},\qquad b=\lambda'=\lambda/t^2,\qquad
 a=\lambda\lambda''=b^2(1-2t).
\end{equation}
Here primes denote differentiation in \(t\). For each fixed \(t\),
the map \(x\mapsto Q_0(x/\lambda(t))\) is harmonic. Its error in
\eqref{eq:wave} is therefore just its covariant acceleration. Our aim
is to correct this map so that the error and all its spacetime
derivatives are smaller than any prescribed power of \(\lambda\)
throughout the whole region \(|x|<2t\).

The difficulty is to obtain this accuracy up to the light cone.
In the stereographic coordinate \(y=x/\lambda\) we solve successive
Jacobi equations along the sphere. Their solutions can grow at
infinity. For instance, a term of order \(n\) can contain the factor
\[
             \lambda^n |y|^{n-1}=\lambda |x|^{n-1}.
\]
On the light cone \(|x|=t\) this is \(\lambda t^{n-1}\), which is
larger than \(\lambda^2\) for every fixed \(n\) and sufficiently small
\(t\). At \(|x|=\lambda^{1/4}\), however, it is \(\lambda^{(n+3)/4}\).

Krieger, Schlag and Tataru \cite[\S2]{KST} constructed arbitrarily
accurate approximations about a shrinking round sphere by solving
successive equations near the sphere and near the light cone. Here
we solve the outer wave equations in the physical coordinate \(x\)
and match the expansions at \(x=0\) to those of the inner solutions
as \(|y|\to\infty\). We join the two approximations at
\(|x|\asymp\lambda^\eta\), where \(\eta=1/4\), and increase the
number of terms in each as \(t\downarrow0\).

To expand the coefficients of the Jacobi operator at infinity we use
a global orthonormal frame which extends smoothly across \(P_\infty\).
Let \(E=Q_0^*TN_0\). For a two-sided immersion in a three-manifold,
\(E\simeq TS^2\oplus\underline{\mathbb R}\) is trivial. In general,
\(E\) is orientable and hence \(w_2(E\oplus E)=2w_2(E)=0\).
Thus \(E\oplus E\) is trivial, since the second Stiefel--Whitney
class determines oriented real bundles of rank at least three over
\(S^2\).
In Sections~\ref{flatprof:section} and~\ref{evo:section} take \(k=1\)
if \(E\) is trivial and \(k=2\) otherwise. Let \(N=N_0^k\) have
the product metric \(g\) and let \(Q=(Q_0,\ldots,Q_0)\). Then
\(Q^*TN=E^{\oplus k}\), and for \(k=2\) either projection takes
wave maps into \(N\) to wave maps into \(N_0\). By a local change
of frame we may assume that the connection form vanishes at
\(P_\infty\).

Since \(dA_{Q^*g}=k\,dA_{Q_0^*g_0}\) has density \(O(|y|^{-4})\)
at infinity, we can choose the origin so that
\(\int_{\mathbb R^2}y\,dA_{Q^*g}=0\). This translation preserves
the pole and the translation fields in each factor. Set
\[
  p=Q(P_\infty),\qquad r=|y|,\qquad \rho=|x|=\lambda r,\qquad
  \varpi=1+r.
\]
Let \(H=-D\tau_y(Q)\) be the planar Jacobi operator and
\(\Lambda=y\cdot\nabla_y\) the dilation vector field.
On the components of a section in this frame, differentiation in
\(t\) at fixed \(x\) acts by \(\mathcal D=\partial_t|_y-t^{-2}\Lambda\).
The defect of \(P\) is \(\mathcal T(P)=D_tP_t-\tau_x(P)\).

The main result of this section is the following proposition, in which
a single approximate wave map suffices for all orders of accuracy.

\begin{proposition}\label{flatprof:profile}
For some \(t_0>0\) there exists a smooth map
\(P:(0,t_0]\times\mathbb R^2\to N\), equal to \(p\) for \(\rho\ge3t\), with
the following properties. It takes the form
\(P(t,x)=\exp_{Q(y)} S(t,y)\), where \(S(t,y)\in T_{Q(y)}N\) lies in
a fixed neighbourhood of the zero section on which the exponential map
is regular. The derivatives of \(S\) below act on its components in the
chosen frame. For every multi-index \(\beta\), on
\(\rho\le2\lambda^\eta\),
\begin{align}
 |\partial_y^\beta S|&\le C_\beta b^2 \varpi^{1-|\beta|}\log(2+\varpi),\qquad
 |\partial_y^\beta(\lambda\mathcal D S)|\le C_\beta b^2 \varpi^{-|\beta|}\log(2+\varpi).
 \label{flatprof:innerbounds}
\end{align}
On \(\rho\ge\lambda^\eta\), \(P\) lies in a normal chart at \(p\).
In that chart
\begin{equation}\label{flatprof:outerbounds}
 |(\lambda\partial_x)^\beta(\lambda^\ell\partial_t^\ell P)|
       \le C_{\beta,\ell}\lambda,\qquad
 \ell=0,1,\quad |\beta|+\ell\ge1 .
\end{equation}
For every \(d\ge0\) and \(A>0\), the defect \(\mathcal T(P)\) and its
covariant spacetime derivatives of order at most \(d\) on \(\rho<2t\)
are \(O_{d,A}(\lambda^A)\).
\end{proposition}

To correct \(P\) we must allow for negative eigenvalues of \(H\),
a nontrivial kernel and the absence of a spectral gap at zero.
In Section~\ref{evo:section} we obtain a polynomial bound for the
propagator on the nonnegative spectral subspace in the rescaled time
\(s\sim t^2/\lambda\). The exponent depends on the number of derivatives.
The last estimate in Proposition~\ref{flatprof:profile} allows us to
integrate the localised defect from \(s=\infty\) at every Sobolev order. The construction of \(P\) also involves Jacobi fields outside \(L^2\).
For example, the first correction requires us to solve \(HU=G\),
where \(G=dQ(\Lambda)\) is the dilation field. For \(U=O(r\log r)\)
with \(\partial_rU=O(\log r)\), Green's formula forces \(G\) to be
orthogonal to the translations. This accounts for our choice of origin.

\subsection{Jacobi fields at the point at infinity}\label{geo:fields}
At higher orders the inner corrections may contain harmonic
quadratics at infinity. Since the translation fields decay like
\(r^{-2}\), these quadratics can give a nonzero boundary term in
Green's formula.
More generally, in the coordinate \(v=1/(y_1+iy_2)\) at \(P_\infty\),
the constant, linear and quadratic terms in the Taylor expansion of a
Jacobi field give the terms of orders \(1\), \(r^{-1}\) and \(r^{-2}\)
on the plane. The following proposition shows that under
\eqref{eq:pole-condition} these three terms determine the Jacobi field.
Let \(I_0\) denote the index of the energy Hessian of \(Q_0\) on \(S^2\),
which is finite by ellipticity. For \(1\le\alpha\le k\) (where \(k\) was defined at the start of Section~\ref{flatprof:section} as the number of copies of the original target manifold) and \(i=1,2\),
let \(Q_i^{(\alpha)}\) denote the translation field
\(\partial_{y_i}Q_0\) in the \(\alpha\)th factor, extended by zero in
the other factors. Since the Jacobi operator acts componentwise,
\(
 \mathcal K_j(Q,P_\infty)=\mathcal K_j(Q_0,P_\infty)^{\oplus k}.
\)

\begin{proposition}\label{geo:jets}
Let \(Q_0:S^2\to(N_0,g_0)\) be any conformal harmonic immersion,
with \(k\) and \(Q\) as above. The area and energy indices of \(Q_0\)
agree. If all energy Jacobi fields of \(Q_0\) arise from conformal
reparametrisations, then \eqref{eq:pole-condition} holds at every
pole. This is the case when \(N_0\) is a surface. In dimension three
a two-sided immersion of area index at most one also satisfies
\eqref{eq:pole-condition} at every pole. The planar Jacobi form of \(Q\) has index \(kI_0\). Its negative
spectral subspace is spanned by smooth, exponentially decaying
eigensections. Its \(L^2(\mathbb R^2,dy)\) kernel is
\(\mathcal K_2(Q,P_\infty)\). If \(Q_0\) satisfies \eqref{eq:pole-condition}
at \(P_\infty\), this kernel is spanned by the \(2k\) fields
\(Q_i^{(\alpha)}\). In this case their quadratic terms at the pole are
trace-free and linearly independent, and \(\mathcal K_3(Q,P_\infty)=0\).
\end{proposition}

\begin{proof}
Micallef \cite[Lemma~3.2]{Micallef} proved that the area and energy
indices agree for minimal two-spheres. See also Ejiri and Micallef
\cite[Theorem~1.1 and Remark~(2) following it]{EM}. We recall the
argument since we also need the relation between the two kernels.

By conformal invariance we may take \(h=Q_0^*g_0\) as the domain metric.
Let \(A\) be the second fundamental form of \(Q_0\). For
\(J=dQ_0(X)+Z\), with \(Z\) normal, the trace-free part of the
variation of the induced metric is \(B(J)=(\mathcal L_X h-2\langle A,Z\rangle)^\circ\). The energy Hessian \(\mathfrak q_0\) and the
area Hessian \(\mathfrak a\) satisfy
\[
 \mathfrak q_0(J,J)=\mathfrak a(Z,Z)
       +\tfrac12\int_{S^2}|B(J)|_h^2\,dA_h.
\]
Indeed, the area Hessian depends only on the normal variation, and
in an \(h\)-orthonormal frame the coefficient of \(s^2\) in
\(\tfrac12\operatorname{tr}(I+sC)-\sqrt{\det(I+sC)}\) is
\(\tfrac14|C^\circ|^2\) for any symmetric \(C\).
Thus the energy index is at most the area index. For the reverse
inequality we seek a tangential component which makes the variation
conformal to first order.
The cokernel of \(X\mapsto(\mathcal L_Xh)^\circ\) consists of the
real parts of holomorphic quadratic differentials and hence vanishes
on \(S^2\). We can therefore choose \(X_Z\) linearly in \(Z\) so
that \(B(dQ_0(X_Z)+Z)=0\). In the variables \(Z\) and \(X-X_Z\),
the energy Hessian is the direct sum of \(\mathfrak a\) and a
nonnegative form. This gives equality of the indices and, by
polarisation,
\[
 J\in\mathcal K(Q_0)
 \quad\Longleftrightarrow\quad
 \mathfrak a(Z,\cdot)=0\quad\text{and}\quad B(J)=0.
\]
When \(N_0\) is a surface the normal bundle is zero. Thus
\(J=dQ_0(X)\) is a Jacobi field precisely when
\((\mathcal L_Xh)^\circ=0\), i.e., when \(X\) is conformal.

Suppose that \(Q_0\) is two-sided in a three-manifold and has area
index at most one. Let \(J\in\mathcal K_2(Q_0,P_\infty)\) and choose
a unit normal \(\nu\). Then \(f=\langle J,\nu\rangle\) lies in the
kernel of the area Jacobi operator
\[
 L=-\Delta_h-\bigl(|A|_h^2+\operatorname{Ric}(\nu,\nu)\bigr).
\]
Since \(J\) vanishes to second order at the pole, so does \(f\).

Suppose that \(f\not\equiv0\). The index cannot be zero since a first
eigenfunction has no zeros. Thus \(f\) is a second eigenfunction.
By orthogonality to the positive first eigenfunction and Courant's
nodal domain theorem, \(f\) has exactly two nodal domains. Even if
the eigenvalue is multiple, we may take \(f/\|f\|_2\) second in an
orthonormal eigenbasis.

Now \(P_\infty\) is a critical zero of \(f\). By Cheng's theorem
\cite[Theorem~2.5]{g:Cheng}, the nodal set is a finite graph with
valence at least four at each critical zero. Give each component
consisting of a regular circle one vertex of valence two. If the
graph has \(V\) vertices and \(E\) edges, the vertex at \(P_\infty\)
gives \(2E\ge 2V+2\). Thus by Euler's formula the number of nodal
domains is \(1+c+E-V\ge3\), where \(c\) is the number of components.
This contradiction proves that \(J\) is tangential, and \(B(J)=0\)
then gives \((\mathcal L_Xh)^\circ=0\).

Thus under either hypothesis of the proposition, each
\(J\in\mathcal K_2(Q_0,P_\infty)\) has the form \(dQ_0(X)\) for
a conformal vector field \(X\). Since \(Q_0\) is an immersion, \(X\)
vanishes to second order at \(P_\infty\). As in the proof of
Lemma~\ref{lem:hd-choose}, such fields are spanned by the two
translations. This proves \eqref{eq:pole-condition}.

Whenever \eqref{eq:pole-condition} holds for \(Q_0\), the \(2k\)
translation fields span \(\mathcal K_2(Q,P_\infty)\). In the
coordinate \(v=1/(y_1+iy_2)\) the two translations on the domain
have coefficients \(-v^2\) and \(-iv^2\). Their images under
\(dQ_0(P_\infty)\) are linearly independent harmonic quadratics.
Thus the quadratic terms are trace-free and remain independent in
the direct sum. In particular \(\mathcal K_3(Q,P_\infty)=0\).

It remains to pass from the sphere to the plane. By conformal
invariance the two energy Hessians agree on smooth sections supported
away from \(P_\infty\). These sections form a core for the planar
form and are dense in \(H^1\) on the sphere. Indeed, a logarithmic
cutoff between \(|v|=\varepsilon^2\) and \(|v|=\varepsilon\) has
Dirichlet energy \(O(|\log\varepsilon|^{-1})\). A sufficiently
close approximation to a basis of a finite-dimensional negative
subspace still spans a negative subspace of the same dimension.
Thus the two indices agree. The Hessian on the sphere is the direct
sum of \(k\) copies of \(\mathfrak q_0\), giving index \(kI_0\).

Since the connection form vanishes at the pole and \(dv/dy=O(r^{-2})\),
the planar connection coefficients are \(O(r^{-3})\). The curvature
potential is quadratic in \(dQ\) and hence \(O(r^{-4})\). Thus
\(H+\Delta\) is compact from \(H^2\) to \(L^2\) by Rellich's theorem.
In particular \(\sigma_{\mathrm{ess}}(H)=[0,\infty)\).
For \(H\psi=-\mu^2\psi\), \(\mu>0\), testing against \(w^2\psi\)
with \(w=\exp(a\min\{r,R\})\), \(0<a<\mu\), gives
\[
 \|D(w\psi)\|_2^2+(\mu^2-a^2)\|w\psi\|_2^2
 \lesssim \int_{\mathbb R^2}\varpi^{-4}|w\psi|^2\,dy .
\]
We can absorb the integral outside a fixed disc into the left-hand
side. Letting \(R\to\infty\) gives \(e^{ar}\psi\in L^2\), and interior
elliptic estimates give exponential decay of all derivatives.

Finally, \(dy=|v|^{-4}\,d^2v\), so a smooth Jacobi field on the
sphere belongs to \(L^2(dy)\) precisely when its value and first
derivative vanish at the pole. Conversely, suppose \(HJ=0\) and
\(J\in L^2(dy)\). By the same change of measure,
\(\|J\|_{L^2(|v|<2\delta,dA_h)}=o(\delta^2)\).
Let \(H_{S^2}\) be the Jacobi operator of \(Q\) on \((S^2,h)\).
By conformal invariance \(H_{S^2}J=0\) off the pole. Take a smooth
cutoff \(\chi_\delta(v)=\chi(v/\delta)\), where \(\chi=1\) on the
unit disc and \(\chi\) is supported in the disc of radius two.
For any smooth test section \(\phi\),
\[
 \langle J,H_{S^2}\phi\rangle_{L^2(dA_h)}
 =\langle J,H_{S^2}(\chi_\delta\phi)\rangle_{L^2(dA_h)}
 =o(\delta),
\]
since \(\|H_{S^2}(\chi_\delta\phi)\|_{L^2(dA_h)}=O_\phi(\delta^{-1})\).
Thus the equation holds across the pole. Elliptic regularity gives
a smooth extension and hence \(\ker_{L^2(dy)}H=\mathcal K_2(Q,P_\infty)\).
\end{proof}

\begin{remark}[The bounded and \(L^2\) kernels for the round sphere]
Chen, Liu and Wei \cite[Theorem~1.1]{CLW} showed that the space of
bounded Jacobi fields along a finite-energy harmonic map
\(\mathbb R^2\to S^2\) of degree \(d\) has real dimension \(4|d|+2\).
For the identity map of the round sphere, the six infinitesimal
M\"obius transformations therefore span the bounded kernel.
By the calculation at the end of the proof of Lemma~\ref{lem:hd-choose},
only the translations vanish to second order at the pole. These
span the \(L^2(dy)\) kernel by Proposition~\ref{geo:jets}.
\end{remark}

\subsection{The Jacobi equation with prescribed growth}

We first compute the correction \(X_2\) to the shrinking sphere
\(Q_\lambda(t,x)=Q(x/\lambda(t))\). Let \(G=dQ(\Lambda)\) in the
centred coordinates. At fixed \(x\),
\(\partial_t y=-(b/\lambda)y\), so
\(\partial_t Q_\lambda=-(b/\lambda)G\) and
\(D_tG=-(b/\lambda)D_\Lambda G\). Since
\(\lambda^2(b/\lambda)'=a-b^2\), we obtain
\[
 \lambda^2D_t\partial_tQ_\lambda=b^2(G+D_\Lambda G)-aG.
\]
To see how \(X_2\) cancels this acceleration, replace \(\lambda\)
temporarily by \(\zeta\lambda\), where \(\zeta>0\) is constant. This leaves
\(\partial_t y=-(b/\lambda)y\) unchanged in the new coordinate
\(y=x/(\zeta\lambda)\). For \(P=\exp_{Q(y)}(\zeta^2X_2(t,y))\), the time
derivatives of \(X_2\) therefore first enter
\[
 (\zeta\lambda)^2\mathcal T(P)=(\zeta\lambda)^2D_t\partial_tP-\tau_y(P)
\]
at order \(\zeta^4\). Since \(-D\tau_y(Q)=H\), cancellation at order
\(\zeta^2\) requires
\[
 HX_2=-b^2(G+D_\Lambda G)+aG.
\]
Dilations preserve harmonicity, so \(HG=0\). Applying the product
rule \(H(fG)=-(\Delta f)G-2D_{\nabla f}G\) with \(f=r^2/4\)
gives \(H(r^2G/4)=-(G+D_\Lambda G)\). We can therefore take
\begin{equation}\label{flatprof:first}
          X_2=b^2 r^2G/4+aU,\qquad HU=G.
\end{equation}
The equation \(HU=G\) accounts for the logarithm in
\eqref{flatprof:innerbounds}. As in the proof of Proposition~\ref{geo:jets},
\(H=-\Delta+O(r^{-3})\partial_y+O(r^{-4})\) in our frame.
In polar coordinates \(y=r(\cos\theta,\sin\theta)\) the reciprocal
coordinate is \(v=e^{-i\theta}/r\). Since \(\Lambda v=-v\), the
linear term in the Taylor expansion of \(Q\) at \(v=0\) gives
\[
 G=r^{-1}L_1(\theta)+O(r^{-2}),\qquad \partial_\theta^2 L_1=-L_1.
\]
Thus \(rL_1(\theta)\) is harmonic, whereas
\[
 -\Delta\bigl(-\tfrac12 r\log r\,L_1(\theta)\bigr)
       =r^{-1}L_1(\theta).
\]
We therefore seek \(U=O(r\log r)\) with \(\partial_rU=O(\log r)\).
Since \(a=O(b^2)\), this gives \(X_2=O(b^2r\log r)\) at infinity,
as required in \eqref{flatprof:innerbounds}.

At this growth rate the boundary term in Green's formula against
a translation field \(Q_i^{(\alpha)}=O(r^{-2})\) is
\(O(R^{-1}\log R)\) on \(r=R\). Hence \(G\) must be orthogonal
to each translation field. Our choice of origin ensures this.
Indeed, if \(Q_0^*g_0=e^{2\omega_0}|dy|^2\), conformality gives
\[
 \int_{\mathbb R^2}\langle G,Q_i^{(\alpha)}\rangle\,dy
       =\int_{\mathbb R^2}y_i e^{2\omega_0}\,dy=0,
       \qquad i=1,2,\quad 1\le\alpha\le k .
\]
At higher orders we can impose these orthogonality conditions
by adding harmonic quadratics.

To match the inner and outer solutions we need to differentiate
the expansions at infinity term by term. We say that a section
\(W\) has an expansion of order \(d\) if its components in our
frame satisfy, for each integer \(L\le d\),
\[
 W(r,\theta)=\sum_{L\le\ell\le d} r^\ell P_\ell(\theta,\log r)
       +O\bigl(r^{L-1}(1+\log r)^C\bigr),
\]
where each \(P_\ell\) is a polynomial in \(\log r\) whose coefficients
are trigonometric polynomials in \(\theta\). The same bound must hold
for the remainder after any number of applications of \(r\partial_r\)
and \(\partial_\theta\). The exponent \(C\) may depend on \(L\) and
the derivatives. The coefficients of \(H\) have such expansions by
smoothness at \(v=0\).

\begin{lemma}\label{flatprof:ell}
For any integer \(d\ge2\), a smooth forcing \(f\) with an expansion of order \(d-2\)
admits a smooth solution of \(HU=f\) with an expansion of order \(d\).
The solution can be chosen linearly in \(f\).
For the dilation field \(G\) there is a solution \(HU=G\) of size
\(O(r\log r)\), with a full expansion of order one.
\end{lemma}

\begin{proof}
The case \(d=2\) shows why we need
\(\mathcal K_3(Q,P_\infty)=0\) in Proposition~\ref{geo:jets}.
Indeed, if \(0\ne J\in\mathcal K_3(Q,P_\infty)\), then
\(J=O(r^{-3})\). For any solution \(U\) with an expansion of
order two, the boundary term in Green's formula against \(J\)
on \(r=R\) is \(O(R^{-1}(1+\log R)^C)\). Thus even for compactly
supported \(f\) we would require
\(
             \int_{\mathbb R^2}\langle f,J\rangle\,dy=0.
\)

We seek \(U=V+W\), where \(V\) is a finite sum of terms in the
expansion at infinity, cut off near the origin. We shall solve for
\(W\) on the sphere. With \(h=Q_0^*g_0=e^{2\omega_0}|dy|^2\), the
equation becomes
\[
 H_{S^2}W=e^{-2\omega_0}F,\qquad F=f-HV.
\]
If \(F\) has order \(-3\), then \(e^{-2\omega_0}\asymp r^4\) gives
\(e^{-2\omega_0}F=O(|v|^{-1}\log^C(1/|v|))\) near the pole.
Thus the right-hand side belongs to \(L^q(S^2,dA_h)\) for \(1<q<2\).
Since \(dA_h=e^{2\omega_0}dy\), the Fredholm alternative gives
a solution on the sphere if and only if
\[
 \Phi_V(J)=\int_{\mathbb R^2}\langle f-HV,J\rangle\,dy=0
        \qquad\text{for all }J\in\mathcal K(Q).
\]

Suppose first that \(d\ge2\). To obtain \(F\) of order \(-3\) we
cancel the terms of \(f\) down to and including order \(-2\).
For \(z=\log r\),
\[
 \Delta\bigl(r^\ell e^{im\theta}P(z)\bigr)
 =r^{\ell-2}e^{im\theta}\bigl((\ell+\partial_z)^2-m^2\bigr)P(z).
\]
Each factor \(\partial_z+\ell\pm m\) is invertible on polynomials
unless \(\ell\pm m=0\), in which case we integrate in \(z\).
Since \(H+\Delta\) lowers the radial order by at least four, we
can solve successively for the terms in \(V\) of orders
\(d,d-1,\ldots,0\).

By allowing \(V\) to grow at infinity, we can prescribe \(\Phi_V\)
through the boundary term in Green's formula while keeping
\(f-HV\) of order \(-3\). To satisfy the orthogonality conditions we use three corrections
\(V_2,V_1,V_0\) with leading terms
\[
 r^2B_2(\theta),\qquad rB_1(\theta),\qquad c\log r,
\]
where \(B_j\) is a \(T_pN\)-valued angular harmonic of degree \(j\)
and \(c\in T_pN\). We again cut off near the origin. Both \(HV_1\)
and \(HV_0\) have order at most \(-3\). For \(V_2\) we use the
same recursion to add a term of order zero which cancels the term
of order \(-2\) in \(H(r^2B_2)\).

Let \(\mathcal K_j=\mathcal K_j(Q,P_\infty)\). For \(j=1,2\) and
\(J\in\mathcal K_j\), we have
\(J=r^{-j}J_j(\theta)+O(r^{-j-1})\). Green's formula gives
\begin{equation*}
 \Phi_{V+V_j}(J)-\Phi_V(J)
 =\lim_{R\to\infty}\int_{r=R}
   \bigl(\langle D_rV_j,J\rangle-\langle V_j,D_rJ\rangle\bigr)\,dS=2j\int_0^{2\pi}\langle B_j(\theta),J_j(\theta)\rangle\,d\theta.
\end{equation*}
Only the terms of degrees \(j\) and \(-j\) contribute to the limit.
By the Jacobi equation the first nonzero homogeneous term in the
Taylor expansion of \(J\) at the pole is harmonic. Hence \(J\mapsto J_j\) embeds
\(\mathcal K_j/\mathcal K_{j+1}\) into the space of angular harmonics
of degree \(j\). As \(B_j\) varies, the last integral gives every
linear functional on this quotient.

By Proposition~\ref{geo:jets}, \(\mathcal K_3=0\), so we can first
choose \(B_2\) to cancel \(\Phi_V\) on \(\mathcal K_2\). The
remaining functional on \(\mathcal K_1\) descends to
\(\mathcal K_1/\mathcal K_2\). We can therefore cancel it by
choosing \(B_1\) without changing the pairings on \(\mathcal K_2\).
The functional now depends only on \(J(P_\infty)\). By Green's
formula, adding \(V_0\) changes it by
\(2\pi\langle c,J(P_\infty)\rangle\), so we can choose \(c\) to
cancel it on all of \(\mathcal K(Q)\).

For \(f=G\) the growth bound excludes the quadratic correction.
In normal coordinates at \(p\), the harmonic map equation at \(v=0\)
implies that the quadratic term of \(Q\) is trace-free. Since our
frame is parallel to first order at the pole and \(\Lambda v=-v\),
\[
 G=r^{-1}L_1(\theta)+r^{-2}L_2(\theta)+O(r^{-3}),
 \qquad \partial_\theta^2 L_j=-j^2L_j,\quad j=1,2.
\]
Taking \(V=-\tfrac12r\log r\,L_1+L_2/4\) near infinity gives
\(G-HV\) of order \(-3\). For \(J\in\mathcal K_2\) the boundary
term for \(V\) tends to zero. Since the translation fields span
\(\mathcal K_2\), the centroid identity gives
\[
 \Phi_V(J)=\int_{\mathbb R^2}\langle G,J\rangle\,dy=0.
\]
Thus we need only \(V_1\) and \(V_0\), both of which preserve
the \(O(r\log r)\) bound.

In both cases we now include the corrections in \(V\) and solve
\(H_{S^2}W=e^{-2\omega_0}F\) with \(W\in W^{2,q}\) orthogonal
to \(\mathcal K(Q)\). Then \(U=V+W\) is smooth on the plane. For \(d\ge2\)
we obtain a linear map \(f\mapsto U\) by fixing linear right
inverses for the polynomial operators and the finite-dimensional
pairings.

It remains to show that \(W\) has an expansion of order zero.
For any integer \(M\ge2\), continue the recursion for \(F\) to obtain the terms
of orders \(-1,\ldots,-M\) in a particular solution of \(HT=F\).
Their sum \(T_M\) satisfies
\(F-HT_M=O(r^{-M-3}(1+\log r)^C)\) with the corresponding
derivative bounds. In the coordinate \(v\), all terms of \(T_M\)
have positive radial order. Their second derivatives are at worst
\(O(|v|^{-1}\log^C(1/|v|))\) and the boundary terms on small
circles tend to zero. Thus \(T_M\) belongs locally to \(W^{2,q}\)
and
\[
 H_{S^2}(W-T_M)=e^{-2\omega_0}(F-HT_M)
\]
holds across the pole. Derivatives of order \(j\) of the right-hand
side are \(O(|v|^{M-1-j}\log^C(1/|v|))\), so it extends as a
\(C^{M-2}\) function. Interior elliptic regularity gives
\(W-T_M\in C^{M-1}\) near the pole. We can therefore expand
\(W-T_M\) to any prescribed Taylor order by taking \(M\) sufficiently
large. This also gives the differentiated remainder bounds, since
\(r\partial_r\) and \(\partial_\theta\) are linear combinations of
\(v_i\partial_{v_j}\) in the real coordinates \(v_1,v_2\) of \(v\).
\end{proof}

\subsection{Proof of Proposition~\ref{flatprof:profile}}

We construct the inner expansion by successive applications of
Lemma~\ref{flatprof:ell}. Since \(\lambda^n r^\ell=\lambda^{n-\ell}\rho^\ell\),
terms of arbitrarily high inner order can contribute to the same
power of \(\lambda\) in the outer expansion. We therefore solve the
exterior wave equations in order of increasing \(n-\ell\).
Neither expansion need converge. We match finite truncations on
\(\rho\asymp\lambda^\eta\) and interpolate in time between successive
approximations of increasing order as \(t\downarrow0\).

\subsubsection{The expansion in the rescaled plane}

Choose \(U\) as in Lemma~\ref{flatprof:ell} and let \(X_2\) be given by
\eqref{flatprof:first}. As before, take \(y=x/(\zeta\lambda)\) and consider
the formal expansion
\[
 P_\zeta=\exp_Q S(\zeta),\qquad S(\zeta)=\sum_{n\ge2}\zeta^n X_n(t,y).
\]
We apply the inverse of the fibre differential of \(\exp_Q\) to
\((\zeta\lambda)^2\mathcal T(P_\zeta)\) and equate powers of \(\zeta\) at fixed
\(y\). Since the time derivatives carry a factor \(\zeta^2\lambda^2\),
the only term involving \(X_n\) at order \(n\) is \(HX_n\).
Thus \(HX_n=f_n\), where \(f_n\) depends only on the preceding
coefficients. We may take all the odd coefficients to be zero.

We shall choose \(\lambda^{-n}X_n\) to be a polynomial in
\(t^{-1}\) whose coefficients have expansions of order at most
\(n-1\). This holds for \(n=2\). Suppose it holds up to order
\(n-2\), where \(n\ge4\) is even. Since
\(\lambda^{-m}\mathcal D\lambda^m=\mathcal D+m t^{-2}\),
\(\lambda^{-n}f_n\) is again a polynomial in \(t^{-1}\).

To apply Lemma~\ref{flatprof:ell} we need to show that the
coefficients of this polynomial have radial order at most \(n-3\).
In calculating \(f_n\) we may set \(X_i=0\) for \(i\ge n\).
In normal coordinates at \(p\), the coefficient of \(\zeta^i\) in
\(P_\zeta\) then has radial order at most \(i-1\). This follows by
Taylor expansion of \(\exp_Q\) for \(i>0\) and from
\(Q=O(r^{-1})\) for \(i=0\). For smooth multipliers such as
the Christoffel symbols the corresponding bound is \(i\). Each
spatial term in \(f_n\) contains at least one differentiated
factor of \(P_\zeta\) and two spatial derivatives in all. Its radial
order is therefore at most \(n-3\). Although \(\mathcal D\)
preserves radial order, the
factor \(\zeta^2\lambda^2\) in front of the time derivatives gives
the same bound \((n-2)-1\). Applying Lemma~\ref{flatprof:ell}
with \(d=n-1\) to each coefficient of \(\lambda^{-n}f_n\)
completes the induction.

Let \(S^{(n_*)}(\zeta)\) denote the sum through order \(n_*\). On
\(r\le2\lambda^{\eta-1}\) let \(\delta=\lambda\varpi\lesssim\lambda^\eta\).
For \(0\le \zeta\le1\) and \(m\ge1\),
\[
 |\partial_\zeta^m\partial_y^\beta\mathcal D^d S^{(n_*)}(\zeta)|
 \lesssim t^{-C}\delta^m\varpi^{-1-|\beta|},
\]
since \(\log(2+\varpi)=O(t^{-1})\) and only terms with \(n\ge m\)
contribute. For each fixed \(n_*\), \(S^{(n_*)}(\zeta)\to0\) as \(t\downarrow0\),
uniformly for \(0\le \zeta\le1\) and \(r\le2\lambda^{\eta-1}\). Thus each differentiation
in \(\zeta\) gives a factor \(\delta\) in the scaled equation, even
when it falls on \(\zeta^2\lambda^2\). Since the coefficients through
order \(n_*\) vanish, Taylor's formula at \(\zeta=0\) bounds the
scaled defect at \(\zeta=1\) by \(O(t^{-C}\delta^{n_*+1})\). The same
argument applies after any fixed number of \(y\)-derivatives and
applications of \(\mathcal D\). Hence for
\(P_{\mathrm{in}}=\exp_Q S^{(n_*)}(1)\) we have
\[
 |D_t^d D_x^\beta\mathcal T(P_{\mathrm{in}})|
 \lesssim t^{-C}\lambda^{\eta(n_*+1)-2-|\beta|}.
\]
On the light cone \(\rho=t\), however, we have \(\delta\asymp t\),
so no fixed power of \(\delta\) is \(O(\lambda)\) as \(t\downarrow0\).

\subsubsection{The wave equation on the punctured plane}

To extend the approximation to \(\rho=2t\) we use normal
coordinates \(w=\exp_p^{-1}u\). The wave map equation becomes
\(\Box w=\mathcal N_{\mathrm{out}}(w,\partial w)\), where
\(\Box=\partial_t^2-\Delta_x\) and
\[
 \mathcal N_{\mathrm{out}}^\alpha(w,\partial w)
 =\sum_{\mu,\nu}\Gamma^\alpha_{\mu\nu}(w)
 \left(\sum_{i=1}^2 \partial_{x_i}w^\mu\,\partial_{x_i}w^\nu
                 -\partial_t w^\mu\,\partial_t w^\nu\right).
\]
Consider the inner expansion in these coordinates, with \(\zeta=1\)
and \(n=0\) corresponding to \(Q\). A term of order \(n\) and
radial power \(\ell\) takes the form
\begin{equation}\label{flatprof:table}
 \lambda^n r^\ell c_{n,\ell}(t,\theta,\log r)
   =\lambda^j\rho^\ell
      c_{n,\ell}(t,\theta,\log\rho-\log\lambda),\qquad j=n-\ell .
\end{equation}
Here \(c_{n,\ell}\) is polynomial in \(t^{-1}\) and its last
argument, with trigonometric polynomial coefficients. Since
\(\ell\le n-1\), we have \(j\ge1\). For each \(j\) we must
therefore construct a wave \(O_j\) whose expansion at \(x=0\)
matches the terms on the right of \eqref{flatprof:table} with
this \(j\), including the factor \(\lambda^j\). The lowest
possible power of \(\rho\) is \(-j\).

For the wave equation it is convenient to use the weights
\[
  W_q(t,\rho)=e^{-q/(t+\rho)},\qquad W_q(0,0)=0,\qquad q>0.
\]
Indeed, if \((u,z)\) lies in the backward light cone of \((t,x)\)
and \(u\ge0\), then \(u+|z|\le t+\rho\). Hence
\(W_q(u,|z|)\le W_q(t,\rho)\) throughout the region of integration
in the solution formula. On the matching annulus
\(\rho\asymp\lambda^\eta\) we have \(\rho=o(t^2)\), so
\(W_q(t,\rho)\sim\lambda^q\).

\begin{lemma}\label{flatprof:exterior}
There are smooth functions \(O_j\), \(j\ge1\), on
\(t\ge0\), \(\rho>0\), \(t+\rho\le1\), satisfying
\[
  \Box O_j=F_j,\qquad
  F_j=[\sigma^j]\mathcal N_{\mathrm{out}}\bigg(
          \sum_{i<j}\sigma^iO_i,\sum_{i<j}\sigma^i\partial O_i\bigg),
\]
where \([\sigma^j]\) denotes the Taylor coefficient at \(\sigma=0\).
For each integer \(L\ge-j\),
\[
  O_j(t,x)=\sum_{\ell=-j}^L \rho^\ell
         P_{j,\ell}(t,\theta,\log\rho)+E_{j,L}(t,x).
\]
Each \(P_{j,\ell}\) is a finite sum of terms
\(\gamma(t)e^{im\theta}(\log\rho)^q\), where \(m\in\mathbb Z\),
\(q\) is a nonnegative integer and
\(\partial_t^d\gamma=O_\epsilon(\lambda^{j-\epsilon})\) for all
\(d\ge0\). For all \(d,\beta\),
\begin{equation}\label{flatprof:weight}
 |\partial_t^d\partial_x^\beta E_{j,L}|
 \le C\,\rho^{L+1-|\beta|-\epsilon}W_{j-\epsilon}(t,\rho),
 \qquad 0<\epsilon<1,
\end{equation}
where \(C\) may depend on \(j,L,d,\beta\) and \(\epsilon\).
For some \(\delta_{j,L}>0\), the sum agrees term by term with
\eqref{flatprof:table} at outer order \(j\) through power \(L\)
for \(0<t<\delta_{j,L}\).
\end{lemma}

\begin{proof}
Both differentiated factors in \(\mathcal N_{\mathrm{out}}\)
have positive outer order, so \(O_j\) cannot enter \(F_j\).
We proceed by induction on \(j\), starting with \(F_1=0\).
Suppose we have constructed \(O_i\) for \(i<j\).
The lowest possible power in \(F_j\) is \(-j-2\). Its expansion
satisfies the same remainder estimate \eqref{flatprof:weight},
since \(W_qW_{q'}=W_{q+q'}\). Indeed, in each product we expand
each factor further by the sum of the pole orders of the other
factors, allowing for the spatial derivatives, and divide
\(\epsilon\) among the factors.

Consider, for example, the first cancellation in \(\Box O_1=0\).
The \(r^{-1}\) term of \(\exp_p^{-1}Q\) and the \(r\log r\) term
of \(X_2\) in \eqref{flatprof:first} both have \(n-\ell=1\).
Since \(G=dQ(\Lambda)\) has leading term \(r^{-1}L_1\), the former
is \(-r^{-1}L_1=-\lambda\rho^{-1}L_1\). For the latter we use
\(a=\lambda\lambda''\) to obtain
\[
 -\tfrac12 a r\log r\,L_1
    =-\tfrac12\lambda''\rho(\log\rho-\log\lambda)L_1.
\]
The term involving \(\log\lambda\) is linear in \(x\). The remaining
term cancels the contribution of the pole at order \(\rho^{-1}\),
since \(\partial_\theta^2 L_1=-L_1\) gives
\[
 \partial_t^2\bigl(-\lambda\rho^{-1}L_1\bigr)
   =-\lambda''\rho^{-1}L_1
   =\Delta_x\bigl(-\tfrac12\lambda''\rho\log\rho\,L_1\bigr).
\]

Let \(f_{\ell,m}(t,z)\) and \(p_{\ell,m}(t,z)\) be the coefficients
of \(\rho^\ell e^{im\theta}\) in \(F_j\) and a formal solution \(T_j\),
respectively, where \(z=\log\rho\). The formula for the Laplacian
in the proof of Lemma~\ref{flatprof:ell} gives
\begin{equation}\label{flatprof:radial}
  \big((\ell+2+\partial_z)^2-m^2\big)p_{\ell+2,m}
     =\partial_t^2p_{\ell,m}-f_{\ell,m},\qquad
       p_{\ell,m}=0\quad(\ell<-j).
\end{equation}
Starting at \(\ell=-j-2\), we can solve successively for these
polynomials. If \((\ell+2)^2=m^2\), we take the constant term
of \(p_{\ell+2,m}\) from \eqref{flatprof:table}. When
\(\ell+2=m=0\) we must also take the coefficient of \(z\) from
\eqref{flatprof:table}, since the operator is then \(\partial_z^2\).
No smooth correction at the origin can alter this logarithmic term.

To see that these choices give all the required coefficients,
consider the equation at \(\rho^\ell\) and outer order \(j\).
This is the equation for the coefficient of \(r^\ell\) at
inner order \(n=j+\ell+2\). Indeed, the Laplacian acts on
the term with radial power \(\ell+2\) at order \(n\), whereas
the factor \(\zeta^2\lambda^2\) in the scaled equation means that
the time derivatives act on the term with radial power \(\ell\)
at order \(n-2\). At fixed \(x\),
\[
 \partial_t(\lambda^{n-2} r^\ell)=j t^{-2}\lambda^{n-2} r^\ell,\qquad
 \partial_t\log r=-t^{-2}=\partial_t(\log\rho-\log\lambda).
\]
Thus time differentiation gives the same coefficients on either
side of \eqref{flatprof:table}. The change to normal coordinates at
\(p\) multiplies the equation in fibre coordinates by a smooth
invertible matrix. Thus the transformed defect also vanishes to
every order in \(\zeta\) at fixed \(y\).

Consider a product in the Taylor expansion of
\(\mathcal N_{\mathrm{out}}\). Let \(n_a\) and \(\ell_a\) be the inner
order and radial power of each factor of \(w\) before differentiation,
including those from the Taylor expansion of the Christoffel symbols.
In the scaled equation the product has
\[
 (n,\ell)=
 \begin{cases}
  \big(\sum_a n_a,\ \sum_a\ell_a-2\big)
       &\text{for two spatial derivatives},\\
  \big(\sum_a n_a+2,\ \sum_a\ell_a\big)
       &\text{for two time derivatives}.
 \end{cases}
\]
In either case \(j=n-\ell-2=\sum_a(n_a-\ell_a)\).
There are at least two factors and each has outer order
\(n_a-\ell_a\ge1\). Hence only outer orders strictly less than \(j\)
enter \(F_j\). Since \(n_a\ge0\), only finitely many terms contribute
for fixed \(j,n\). By induction on \(j\) the coefficients of the
source agree for sufficiently small \(t\). Uniqueness in \eqref{flatprof:radial}
with the prescribed constants now gives agreement successively
in \(\ell\).

We use \eqref{flatprof:radial} with the coefficients of \(F_j\)
and the integration constants from \eqref{flatprof:table} for
all \(0<t\le1\). Thus the equation holds formally throughout
this interval and the coefficients of \(T_j\) and their time
derivatives are \(O_\epsilon(\lambda^{j-\epsilon})\).

To realise this expansion by a smooth function \(T_j\) for
\(\rho>0\), we leave the nonpositive powers unchanged and
multiply the term \(B_\ell\) of power \(\ell>0\) by
\(\chi(\rho/\delta_\ell)\), where
\(\chi\) is smooth, equals one on \([0,1]\) and vanishes on
\([2,\infty)\). For \(\ell\ge2\) and \(d+|\beta|\le \ell/4\),
\[
 \big|\partial_t^d\partial_x^\beta
     \big(\chi(\rho/\delta_\ell)B_\ell\big)\big|
 \le C_\ell\rho^{\ell-|\beta|-1/4} W_{j-1/\ell}(t,\rho),
\]
where \(C_\ell\) is independent of \(\delta_\ell\). Indeed, each
spatial derivative of the cutoff contributes at most \(C/\rho\)
and the factor \(\rho^{-1/4}\) absorbs the logarithms.
Choose \(\delta_\ell\downarrow0\) so that
\(C_\ell(2\delta_\ell)^{\ell/4}\le2^{-\ell}\). On the support of the
cutoff we may then replace \(C_\ell\rho^{\ell/4}\) by \(2^{-\ell}\).
For fixed \(L,d,\beta,\epsilon\) we have
\(3\ell/4-1/4\ge L+1\) and \(1/\ell<\epsilon\) for all sufficiently
large \(\ell\). Summing the tail gives \eqref{flatprof:weight}.
The finitely many remaining cutoffs equal one near the origin.

By \eqref{flatprof:radial} every coefficient in the expansion of
\(R_j=F_j-\Box T_j\) vanishes. Hence \eqref{flatprof:weight}
allows us to extend \(R_j\) smoothly across \(x=0\) by zero,
with all spatial derivatives zero there. All its derivatives are
\(O_\epsilon(W_{j-\epsilon})\). The solution of \(\Box V_j=R_j\)
with zero Cauchy data at \(t=0\) is
\[
 V_j(t,x)=\int_0^t(t-u)\int_{|\omega|<1}
 \frac{R_j(u,x+(t-u)\omega)}{2\pi\sqrt{1-|\omega|^2}}\,d\omega\,du .
\]
The bound on \(W_{j-\epsilon}\) in the backward light cone gives
the same estimate for every derivative of \(V_j\) by differentiation
under the integral, including the terms from the upper limit.
In particular, \(V_j\) is smooth across \(\rho=t>0\).

Although \(R_j\) vanishes to every order at \(x=0\), the formula
for \(V_j(t,0)\) involves values of \(R_j\) throughout the
backward light cone. Thus adding \(V_j\) to \(T_j\) may change
the coefficients we have just prescribed. Just as we used the freedom to vary the growth at infinity to
satisfy the orthogonality conditions in Lemma~\ref{flatprof:ell},
we can use the freedom to add a homogeneous solution to satisfy
the matching conditions at the origin. We shall subtract a
free wave \(W\) so that, to any given degree, \(V_j-W\) has
zero Taylor polynomial at \(x=0\) for all sufficiently small \(t\).

Let \(A_m(t,x)\) be the homogeneous term of degree \(m\) in
the Taylor expansion of \(V_j-W\) in \(x\). Since
\(\Box(V_j-W)=R_j\),
\[
             \Delta_x A_{m+2}=\partial_t^2 A_m.
\]
Thus if the lower terms vanish on a time interval, the next
term is harmonic there. For \(m\ge1\) a real homogeneous harmonic
polynomial of degree \(m\) is determined by the single complex
number obtained by applying \(D_+^m\) at the origin, where
\(D_+=\partial_{x_1}+i\partial_{x_2}\).
Indeed, \(D_+^m\) takes the real and imaginary parts of
\((x_1+ix_2)^m\) to \(2^{m-1}m!\) and \(i2^{m-1}m!\), respectively.
It therefore suffices to prescribe, componentwise,
\[
 D_+^m W(t,0)=g_m(t),\qquad g_m(t)=D_+^m V_j(t,0),\qquad m\ge0,
\]
for \(0<t<\sigma_m\). To match the expansions through any given
order we need only finitely many of these identities on a common
interval. We may therefore decrease \(\sigma_m\) as \(m\) increases
to ensure convergence of the series of free waves.

Each \(g_m\) vanishes to every order at zero. For \(m\ge1\)
the estimate for \(V_j\) with \(\epsilon=1/(4m)\) gives
\(|g_m(t)|\le C_m e^{-(j-1/(4m))/t}\). Multiplication by a
smooth cutoff equal to one near zero and supported where
\(C_m e^{-1/(4mt)}\le2^{-m}\) gives a function \(h_m\) with
\[
             |h_m(t)|\le 2^{-m} e^{-(j-1/(2m))/t},\qquad t>0.
\]
Take \(h_0=g_0\) near zero, with a fixed cutoff. Extend each
\(h_m\) by zero to negative times.

On a plane wave with argument \(s=t+e_\phi\cdot x\), where
\(e_\phi=(\cos\phi,\sin\phi)\), the operator \(D_+^m\) acts
as \(e^{im\phi}\partial_s^m\). Thus we can prescribe the
\(m\)-th derivative at the origin by taking an \(m\)-fold
primitive of \(h_m\) and selecting the corresponding Fourier
mode in \(\phi\). With \(Ih(s)=\int_0^s h(u)\,du\), let
\begin{equation}\label{flatprof:harmonic}
 W(t,x)=\int_0^{2\pi}\bigg[
  h_0(t+e_\phi\cdot x)
   +2\operatorname{Re}\sum_{m\ge1}
      e^{-im\phi}(I^m h_m)(t+e_\phi\cdot x)
                         \bigg]\frac{d\phi}{2\pi}.
\end{equation}
Each term solves the free wave equation. After \(d<m\)
derivatives the \(m\)-th summand is bounded by
\[
       2^{1-m}\frac{(t+\rho)^{m-d}}{(m-d)!}W_{j-1/(2m)}(t,\rho),
\]
since \(m-d\) integrations remain. The series therefore converges
in every \(C^d\). For fixed \(d\) and \(\epsilon\) this estimate
bounds the tail by \(O_\epsilon(W_{j-\epsilon})\). For the
finitely many remaining terms we use the bounds on \(g_m\) and
its derivatives to obtain the same estimate.
Angular orthogonality gives
\(D_+^m W(t,0)=h_m(t)\). On the common interval where
\(h_m=g_m\) for \(0\le m\le L\), induction gives
\(A_0=\cdots=A_L=0\).

Thus \(O_j=T_j+V_j-W\) solves \(\Box O_j=F_j\) for \(x\ne0\).
For \(\ell<0\), \(P_{j,\ell}\) is the coefficient of \(\rho^\ell\)
in \(T_j\). For \(\ell\ge0\) we add \(A_\ell(t,x/\rho)\) to this
coefficient. For each fixed \(L\ge-j\) the resulting expansion
agrees with \eqref{flatprof:table} through power \(L\) on an interval
\(0<t<\delta_{j,L}\), which may shrink as \(L\) increases.
Taylor's formula gives \eqref{flatprof:weight} for the additional
remainder, since
\(W_{j-\epsilon}(t,s\rho)\le W_{j-\epsilon}(t,\rho)\) for
\(0\le s\le1\). This completes the induction.
\end{proof}

\subsubsection{Matching the inner and outer expansions}

Let \(w_{\mathrm{in}}=\exp_p^{-1}P_{\mathrm{in}}\) on
\(\lambda^\eta\le\rho\le2\lambda^\eta\) and let
\(w_{\mathrm{out}}=\sum_{j=1}^{j_*}O_j\), with \(O_j\) as in
Lemma~\ref{flatprof:exterior}. By \eqref{flatprof:table},
on this annulus we have
\[
 \lambda^n r^{n-j}=\lambda^j\rho^{n-j}
        \asymp\lambda^{\eta n+(1-\eta)j}.
\]
Thus we expand the inner term of order \(n\) at infinity down
to power \(n-j_*\), and the outer term of order \(j\) at zero
up to power \(n_*-j\). The two sums now range over the same
pairs \(0\le n\le n_*\), \(1\le j\le j_*\). Since there are
only finitely many such pairs, the coefficients agree on a common
interval \(0<t<\delta\).

For each \(n\le n_*\) the omitted inner terms have \(j\ge j_*+1\).
For each \(j\le j_*\) the omitted outer terms have \(n\ge n_*+1\). Hence, with
\(\mu=\min\{(1-\eta)(j_*+1),\eta(n_*+1)\}\),
\[
 |\partial_t^d\partial_x^\beta(w_{\mathrm{in}}-w_{\mathrm{out}})|
 \lesssim t^{-C}\rho^{-|\beta|}\lambda^{\mu-\epsilon}
 \qquad(0<\epsilon<1).
\]
Indeed, on this annulus \(W_q\sim\lambda^q\). Taking
\(\epsilon/(1+\eta)\) in \eqref{flatprof:weight} accounts for the
losses from both \(\rho\) and \(W_q\). In the inner expansion the factor
\(\rho^{-|\beta|}\) follows from \(\partial_x=\lambda^{-1}\partial_y\)
and \(r=\rho/\lambda\).
The same bound for the Taylor remainder in the change to normal
coordinates follows from the estimate on
\(\partial_\zeta^m S^{(n_*)}(\zeta)\), since \(\lambda\varpi\asymp\rho\).
Time derivatives at fixed \(x\) cost only powers of \(t^{-1}\).

We next estimate the outer solution up to \(\rho=3t\).
Expanding \(O_j\) through power \(-j\) in \eqref{flatprof:weight}
gives
\[
 |\partial_t^d\partial_x^\beta O_j|
 \lesssim t^{-C}
 \begin{cases}
  \rho^{-|\beta|}\lambda^{(1-\eta)j-\epsilon},
       &\lambda^\eta\le\rho\le t^2,\\
  \lambda^{(j-\epsilon)/4},&t^2\le\rho\le3t.
 \end{cases}
\]
In the first region \(W_q\le e^q\lambda^q\) and
\(\rho^{-j}\le\lambda^{-\eta j}\). In the second,
\(W_q\le\lambda^{q/4}\) and \(\rho^{-1}\le t^{-2}\). In particular
\(w_{\mathrm{out}}=o(1)\) uniformly.

Consider the defect
\(\mathcal E=\Box w_{\mathrm{out}}-
\mathcal N_{\mathrm{out}}(w_{\mathrm{out}},\partial w_{\mathrm{out}})\).
Replace \(O_j\) by \(\sigma^jO_j\) in the sum for
\(w_{\mathrm{out}}\). The equations
\(\Box O_j=F_j\) cancel all powers through \(\sigma^{j_*}\).
In the Taylor remainder each product contains factors \(O_j\)
or their derivatives with indices summing to at least \(j_*+1\).
Indeed, \(m\) derivatives in \(\sigma\) of the sum involve only
indices \(j\ge m\). Applying the preceding bounds and dividing
\(\epsilon\) among the factors gives, at \(\sigma=1\),
\[
 |\partial_t^d\partial_x^\beta\mathcal E|
 \lesssim t^{-C}
 \begin{cases}
 \rho^{-2-|\beta|}\lambda^{(1-\eta)(j_*+1)-\epsilon},
      &\lambda^\eta\le\rho\le t^2,\\
 \lambda^{(j_*+1-\epsilon)/4},&t^2\le\rho\le3t.
 \end{cases}
\]

Interpolate between \(w_{\mathrm{in}}\) and \(w_{\mathrm{out}}\)
on the annulus with a fixed smooth cutoff in \(\rho/\lambda^\eta\).
Its derivatives of order \((d,\beta)\) are
\(O(t^{-2d}\rho^{-|\beta|})\), so the estimate for the difference
is unchanged up to powers of \(t^{-1}\). Multiply the outer
coordinates by a second cutoff in \(\rho/t\), equal to one for
\(\rho\le2t\) and zero for \(\rho\ge3t\). We have thus obtained
a map whose defect on \(\rho<2t\), with any prescribed number
of derivatives, is \(O(\lambda^A)\) for any given \(A>0\) if
\(n_*\) and \(j_*\) are sufficiently large. It remains to construct a single map \(P\) for which these
estimates hold for every \(A>0\) and every order of differentiation.

We now let the truncation orders increase as \(t\downarrow0\).
To do so we need \eqref{flatprof:innerbounds} and
\eqref{flatprof:outerbounds} with constants independent of the
orders. For \(X_2\), Lemma~\ref{flatprof:ell} and
\eqref{flatprof:first} give
\[
 |\partial_y^\beta X_2|
 +\varpi|\partial_y^\beta(\lambda\mathcal D X_2)|
 \lesssim b^2\varpi^{1-|\beta|}\log(2+\varpi),
\]
since \(\lambda|\partial_t b^2|+\lambda|\partial_t a|=O(b^3)\)
and \(b\varpi=o(1)\). For each fixed \(n>2\) we have
\[
 \frac{|\partial_y^\beta X_n|
 +\varpi|\partial_y^\beta(\lambda\mathcal D X_n)|}
 {b^2\varpi^{1-|\beta|}}
 \lesssim t^{-C}(\lambda\varpi)^{n-2}=o(1).
\]
Here the extra \(\varpi\) in the second term is absorbed by the
factor \(\lambda\) in \(\lambda\mathcal D\). On the annulus the
interpolation changes the left-hand side of
\eqref{flatprof:innerbounds} by \(o(1)\) times the corresponding
bound, since \(\lambda/\rho\asymp\varpi^{-1}\) and we may assume
\(\mu>2\). Thus only \(X_2\) contributes to the leading bound.

For each fixed truncation all the derivatives in
\eqref{flatprof:outerbounds} are \(o(\lambda)\). Indeed, on
\(\lambda^\eta\le\rho\le t^2\) the first physical derivatives of
\(w_{\mathrm{out}}\) are \(O(t^{-C}\lambda^{1-2\eta-\epsilon})\),
which tends to zero for small \(\epsilon\) since \(2\eta<1\).
Each further rescaled spatial derivative contributes a factor
\(\lambda/\rho\) up to powers of \(t^{-1}\). The estimate for the
difference gives the same conclusion on the annulus. For
\(t^2\le\rho\le3t\) the factor \(\lambda^{(1-\epsilon)/4}\)
absorbs all powers of \(t^{-1}\), including those from the cutoff.

Fix the sequences of inner and outer coefficients \(X_n\) and \(O_j\).
Choose increasing pairs \((n_l,j_l)\) of truncation orders and
denote the resulting maps by \(P_l=\exp_Q S_l\). These coordinates
are valid on the whole plane for sufficiently small \(t\), since
the inner correction tends uniformly to zero and both \(Q\)
and \(P_l\) tend uniformly to \(p\) on \(\rho\ge\lambda^\eta\).
To interpolate in time between successive approximations we must
also control \(S_{l+1}-S_l\), since derivatives may fall on the
time cutoff.
Using the same two spatial cutoffs for every \(l\), we can arrange
that for \(d+|\beta|\le l+4\),
\[
 |D_t^dD_x^\beta\mathcal T(P_l)|\lesssim_l\lambda^{4l+10}
                       \,\,\,\,(\rho<2t),\qquad
 |\partial_t^d\partial_x^\beta(S_{l+1}-S_l)|\lesssim_l\lambda^{4l+10}
                       \,\,\,\,(x\in\mathbb R^2).
\]
Here the components of \(S_l\) are evaluated at \(y=x/\lambda\).
Indeed, the two truncations differ only in the additional inner
and outer terms, which are respectively
\(O(t^{-C}\lambda^{\eta(n_l+1)})\) and
\(O(t^{-C}\lambda^{(j_l+1-\epsilon)/4})\). Even after the cutoffs
and change of coordinates, each derivative costs at most
\(t^{-C}\lambda^{-1}\). Thus it suffices to choose \(n_l,j_l\)
large enough. The constants and the time interval may depend
on both pairs of orders.

Let \(t_0=\tau_1>\tau_2>\cdots\) with \(\tau_{l+1}<\tau_l/4\).
On \([\tau_l/2,\tau_l]\) take
\[
 S=S_l+\psi(t/\tau_l)(S_{l+1}-S_l),\qquad P=\exp_Q S,
\]
where \(\psi\) is smooth, equal to one near \(1/2\) and zero
near \(1\). On \([\tau_{l+1},\tau_l/2]\) take \(S=S_{l+1}\).

To estimate the defect during the transition, compare \(P\) with
\(P_l\) in local coordinates. After at most \(l\) derivatives,
each term in the difference of the defects contains
\(S_{l+1}-S_l\) or one of its derivatives. At most \(l+2\)
derivatives fall on the other factors, each contributing at most
\(t^{-C}\lambda^{-1}\). Derivatives of order \(m\) of the time
cutoff are \(O(t^{-m})\). Thus the change in the defect and its
derivatives through order \(l\) is
\(O_l(t^{-C_l}\lambda^{4l+10-(l+2)})\). The same argument applies
to the coordinate expressions for the covariant derivatives.
We may therefore choose \(\tau_l\) so small that throughout
\([\tau_{l+1},\tau_l]\) the defect and its derivatives through
order \(l\) are bounded by \(\lambda^l\) on \(\rho<2t\).

By decreasing \(\tau_l\) we can also impose
\eqref{flatprof:innerbounds} and \eqref{flatprof:outerbounds}
through order \(l\) with constants independent of \(l\).
Indeed, \(X_2\) is common to both maps, all other contributions
are of smaller order and differentiating \(\psi\) introduces
a factor of \(S_{l+1}-S_l\). For any fixed derivative order the
finitely many earlier intervals only enlarge the constants.
Since \(P=p\) on \(\rho\ge3t\), this completes the proof of
Proposition~\ref{flatprof:profile}.

\section{Correction of the approximate solution}\label{evo:section}

Let \(Q_0:S^2\to N_0\) satisfy the hypotheses of
Theorem~\ref{thm:collapse}. As in Section~\ref{flatprof:section},
let \(N=N_0^k\) and \(Q=(Q_0,\ldots,Q_0)\), where \(k=1\) or \(2\).
The kernel condition \eqref{eq:pole-condition} on \(Q_0\) gives
\(2k\) independent translations spanning the planar kernel at \(Q\).
We shall correct the approximate solution \(P\) of
Proposition~\ref{flatprof:profile} near the cone \(|x|\le t\)
to obtain a wave map \(u\) satisfying
\begin{equation}\label{evo:limit}
 u(t,\lambda(t)\,\cdot)\longrightarrow Q
                  \quad\text{in }C^1_{\mathrm{loc}}(\mathbb R^2)
                  \quad(t\downarrow0).
\end{equation}
In the variable \(y=x/\lambda(t)\), the Jacobi operator along
\(x\mapsto Q(x/\lambda(t))\) is \(\lambda^{-2}H\). We now introduce a corresponding rescaled time \(s\). To obtain
the same factor in front of \(\partial_s^2\), we require
\((ds/dt)^2=\lambda^{-2}\). We choose \(ds/dt=-1/\lambda\)
so that \(s\) increases as \(t\) decreases. Fix
\(t_*\in(0,t_0]\) and set
\[
 s=\int_t^{t_*}\frac{du}{\lambda(u)},\qquad
 \lambda=e^{-1/t},\qquad b=\lambda'=\lambda/t^2,\qquad
 \Lambda=y\cdot\nabla_y .
\]
Since \((t^2e^{1/t})'=-(1-2t)e^{1/t}\), we have
\(s\sim t^2e^{1/t}=1/b\to\infty\) as \(t\downarrow0\). Also,
\(b_s=-\lambda\lambda''=-b^2(1-2t)\). Unless otherwise specified,
all spatial norms and inner products are with respect to \(dy\).

If \(H\psi=-\nu^2\psi\) with \(\nu>0\), then \(e^{\pm\nu s}\psi\)
solve \(X_{ss}+HX=0\). In the perturbed equation we integrate the
growing mode from \(s=\infty\) and prescribe the decaying mode at a
finite time. On the nonnegative spectral subspace we construct an
energy satisfying \(|E_s|\lesssim bE\) despite the dilation terms.
Since \(b\sim s^{-1}\), the propagator from \(\sigma\) to \(s\le\sigma\) grows at most
polynomially in \(\sigma/s\). We can thus integrate the rapidly
decaying defect from infinity.

\subsection{The equation for the perturbation}
Let \((e_A)_{1\le A\le\dim N}\) be the global orthonormal frame of
Section~\ref{flatprof:section}, with connection form zero at \(P_\infty\).
In the corresponding fibre coordinates let
\[
 F(y,v)=\exp_{Q(y)}\big(v^Ae_A(y)\big),\qquad L(y,v)=F_v(y,v).
\]
By compactness, \(L(y,v)\) is invertible for \(|v|\) sufficiently
small, uniformly in \(y\).
Since \(P(t,x)=F(y,S(t,y))\), we seek a wave map of the form
\(u(t,x)=F(y,S(t,y)+X(s,y))\). At fixed \(x\) we have
\(-\lambda(\partial_t)_x=\partial_s+b\Lambda\). Hence
\[
 Y:=-\lambda(\partial_t X)_x=X_s+b\Lambda X,\qquad
 \lambda^2(\partial_t^2 X)_x=Y_s+b(\Lambda+1)Y.
\]
We multiply the wave map equation by \(\lambda^2L(y,S+X)^{-1}\)
and expand about \(S\). Proposition~\ref{flatprof:profile} bounds
the defect of \(P\) on \(\rho<2t\), whereas the spectral projections
of \(H\) act on the whole plane. We therefore cut off the defect
alone and solve on \(\mathbb R^2\) the system
\begin{align}
 X_s&=Y-b\Lambda X, \nonumber\\
 Y_s&=-HX-b(\Lambda+1)Y+\mathcal B(X,Y)+\mathcal N(X,Y)+f.
 \label{evo:system}
\end{align}
Here \(\mathcal B\) consists of the remaining linear terms and
\(\mathcal N\) vanishes to second order in \(X,\nabla X,Y\).
The forcing term is
\[
 f=-\chi(x/t)\lambda^2 L(y,S)^{-1}\mathcal T(P),
\]
where \(\chi\) is smooth, equal to one on \(B_{5/4}\) and zero
outside \(B_{7/4}\).
Thus a solution of
\eqref{evo:system} gives a wave map on \(|x|\le5t/4\).

The forcing is extraordinarily small.
For every \(j,N\),
\begin{equation}\label{evo:defect}
                  \|f(s)\|_{H^j}\le C_{j,N}s^{-N}.
\end{equation}
Indeed, on the support of the cutoff, Proposition~\ref{flatprof:profile}
bounds the defect and its physical derivatives by \(O(\lambda^A)\)
for every \(A>0\). Each \(y\)-derivative of the cutoff
contributes a factor \(\lambda/t\). The support has radius
\(O(t/\lambda)\) in \(y\) and \(s\sim t^2/\lambda\).

With \(\partial_i=\partial_{y_i}\), the linear perturbation has the form
\(\mathcal B(X,Y)=B_tY+\sum_i B_i\partial_i X+CX\).
For each nonnegative integer \(j\) and any fixed basis \((J_\ell)\)
of the spherical Jacobi fields we claim that
\begin{align}
 \|B_t\|_{W^{j,\infty}}+\sum_i\|B_i\|_{W^{j,\infty}}\lesssim_j b,
       \qquad
 \|C\|_{W^{j,\infty}}+
          \sum_\ell\Big\|\sum_i B_i\partial_i J_\ell\Big\|_{H^j}
      \lesssim_j b^2.                               \label{evo:coeff}
\end{align}
On the nonnegative spectral subspace of \(H\), the estimate we need
for \(|E_s|\lesssim bE\) is
\[
 \|\mathcal B(X,Y)\|_2\lesssim
 b\big(\|Y\|_2+\langle HX,X\rangle^{1/2}+b\|X\|_2\big).
\]
Take \(X=J\) and \(Y=0\), where \(J\) is a translation field.
Since \(HJ=0\), the right-hand side reduces to \(b^2\|J\|_2\).
With only \(O(b)\) bounds on the coefficients we would obtain
\(|E_s|\lesssim E\), which allows exponential growth in \(s\).

For \(\sum_i B_i\partial_i\) we need the extra factor of \(b\)
only on the spherical Jacobi fields. Indeed, by \eqref{evo:coerc}
below, \(\langle HX,X\rangle^{1/2}\) controls
\(\|\nabla\xi\|_2\), where \(\xi=X-\sum_\ell p_\ell(X)J_\ell\)
and \(|p_\ell(X)|\lesssim\|X\|_2\). The two lines of
\eqref{evo:coeff} give
\[
 \Big\|\sum_i B_i\partial_i X\Big\|_2
 \lesssim b\|\nabla\xi\|_2+b^2\sum_\ell |p_\ell(X)|.
\]
We apply the bound on \(C\) directly to \(X\), since the
\(J_\ell\) need not belong to \(L^2(dy)\).

To prove \eqref{evo:coeff}, let \(K_i=L^{-1}F_{y_i}\) and
\(K_{IJ}=L^{-1}\nabla_I F_J\), where \(F_J=\partial_J F\).
Indices \(i,j\) refer to base coordinates, \(A,B\) to fibre coordinates,
and \(I,J\) to either. Repeated coordinate indices are summed. We use
the pullback of the target connection and the flat connection in the
domain coordinates. For \(V=\lambda(\partial_t v)_x\),
\(v_i=\partial_{y_i}v\) and \(a=\lambda\lambda''\), the chain rule gives
\begin{align*}
 \lambda^2L^{-1}\mathcal T(F(y,v))
 &=\lambda^2(\partial_t^2 v)_x-\Delta_y v\\
 &\quad +(2b^2-a)y_iK_i+(b^2 y_i y_j-\delta_{ij})K_{ij}\\
 &\quad -2K_{iA}(b y_i V^A+v_i^A)
        +K_{AB}\big(V^A V^B-\textstyle\sum_i v_i^A v_i^B\big).
\end{align*}
The linearisation of the spatial terms at \(v=0\) is \(H\).
Substituting \(v=S+X\) and \(V=V_S-Y\), where
\(V_S=\lambda(\partial_t S)_x\), gives \eqref{evo:system}
after the cutoff of the defect.
For instance, the \(A\)th column of \(B_i\) is
\[
 2\big(K_{iA}(y,S)-K_{iA}(y,0)+K_{AB}(y,S)\partial_i S^B\big).
\]
Smoothness at \(P_\infty\) gives \(K_i,K_{iA}=O(\varpi^{-2})\)
and \(K_{ij}=O(\varpi^{-3})\), also after any fixed number of
fibre derivatives. Each \(y\)-derivative gives an additional
factor \(\varpi^{-1}\). Since \(K_{AB}(y,0)=0\) in exponential
coordinates, \(K_{AB}(y,v)=O(|v|)\). Hence
\begin{align*}
 |B_i|&\lesssim |S|(\varpi^{-2}+|\nabla S|),\\
 |B_t|&\lesssim b/\varpi+|S||V_S|,\\
 |C|&\lesssim b^2/\varpi+|S|\varpi^{-3}+\varpi^{-2}|\nabla S|
       +b|V_S|/\varpi+|\nabla S|^2+|V_S|^2.
\end{align*}
The differentiated bounds follow by the product rule.

Let \(R=\lambda^{-3/4}\), so that \(r=R\) corresponds to
\(|x|=\lambda^{1/4}\). For \(r\le R\), \eqref{flatprof:innerbounds} gives
\[
 \varpi^{-1}|S|+|\nabla S|+|V_S|\lesssim b^2\log(2+\varpi).
\]
Since \(bR\log^2(2+R)=o(1)\), we obtain \(B_i,C=O(b^2)\)
and \(B_t=O(b)\), also after differentiation. Every derivative
of positive order of \(J_\ell\) is \(O(\varpi^{-2})\) by smoothness
at \(P_\infty\), so \eqref{evo:coeff} follows on this region.

On \(R\le r\le3t/\lambda\) we can no longer deduce an \(O(b^2)\)
bound on \(B_i\) alone. At \(r=R\),
\(\mathrm{dist}(P,p)=O(R^{-1}+b^2R\log(2+R))=o(\lambda^{1/4})\).
Integrating the bound \(|\partial_x P|\lesssim1\) in
\eqref{flatprof:outerbounds} along radii gives
\(\mathrm{dist}(P,p)\lesssim\lambda r\).
Since \(\varpi^{-2}\le\lambda\), the inverse fibre map and
\eqref{flatprof:outerbounds} give
\[
 |S|\lesssim\lambda\varpi,\qquad
 |\partial_y^\alpha\nabla S|+|\partial_y^\alpha V_S|
       \lesssim_\alpha\lambda+\varpi^{-2}+b/\varpi\lesssim\lambda.
\]
Again \(C=O(b^2)\) and \(B_t=O(b)\), also after differentiation.
For \(B_i\) we obtain
\(|\partial_y^\alpha B_i|\lesssim_\alpha\lambda^2\varpi\lesssim b\).
The decay of \(\partial_i J_\ell\) now gives
\[
 \Big\|\sum_i B_i\partial_i J_\ell\Big\|_{H^j(R\le r\le3t/\lambda)}
 \lesssim_j\lambda^2\Big(\int_R^{3t/\lambda}\frac{dr}{r}\Big)^{1/2}
 \lesssim b^2,
\]
since \(b=\lambda\log^2(1/\lambda)\).
For \(r\ge3t/\lambda\) we have \(P=p\). Thus \(S\) depends only
on \(y\) and extends smoothly across \(P_\infty\) with value zero.
Hence \(V_S=-b\Lambda S\) and \(B_i=O(\varpi^{-3})=O(b^2)\).
The remaining bounds in \eqref{evo:coeff} follow as before.

Finally, \(\mathcal N\) depends smoothly on \(X,\nabla X,Y\)
with uniformly bounded coefficients and spatial derivatives.
Indeed, each \(by_i\) or \(b^2y_i y_j\) multiplies a derivative
of \(F\) in \(y\) with the decay estimated above.

We have thus reduced the nonlinear wave map equation to a perturbation
of \(X_{ss}+HX=0\). The self-adjoint Jacobi operator \(H\) at \(Q\)
is independent of \(s\), so its spectral projections commute with
\(\partial_s\).

\subsection{The nonnegative spectral subspace}
As in the proof of Proposition~\ref{geo:jets},
\[
        H=-\Delta+A_i\partial_i+V,\qquad
        A_i=O(\varpi^{-3}),\quad V=O(\varpi^{-4}),
\]
with corresponding bounds on derivatives. Since the symmetric
perturbation \(H+\Delta\) has relative bound zero with respect to
\(-\Delta\), \(H\) is self-adjoint on \(H^2\). Its essential
spectrum is \([0,\infty)\).
By Proposition~\ref{geo:jets} the negative spectral subspace has
dimension \(n_-=kI_0\), where \(I_0\) is the Morse index of \(Q_0\)
for area. Choose a real orthonormal basis \(\psi_j\) of this subspace
with \(H\psi_j=-\nu_j^2\psi_j\), \(\nu_j>0\). Each \(\psi_j\) and
its derivatives decay exponentially at every rate below \(\nu_j\).

Let \(\Pi=\mathbf{1}_{[0,\infty)}(H)\) and \(H_c=H|_{\Pi L^2}\). Thus
\[
 \Pi X=X-\sum_{j=1}^{n_-}\langle X,\psi_j\rangle\psi_j,
\]
with \(\Pi=I\) if \(n_-=0\). Denote by \(q\) the Jacobi form
of \(H\), given on test sections by \(q(X,Z)=\langle HX,Z\rangle\).
The \(2k\) translation fields \(Q_i^{(\alpha)}\) span
\(\ker H_c=\ker H\). Even on their orthogonal complement in
\(\Pi L^2\), \(q\) cannot control the \(L^2\) norm. Indeed,
for every \(\varepsilon>0\) the range
of \(\mathbf{1}_{(0,\varepsilon)}(H)\) is infinite dimensional
and every \(X\) in this range satisfies
\(q(X,X)=\|H_c^{1/2}X\|_2^2\le\varepsilon\|X\|_2^2\).

We use the spectral projection on the plane and prove coercivity
modulo the Jacobi fields on the sphere. Let \(\mathcal A\) be the
completion of \(C_c^\infty\) in the norm
\[
       \|X\|_{\mathcal A}^2=\|\nabla X\|_2^2+\|X\|_{L^2(B_2)}^2.
\]
The Dirichlet integral is conformally invariant and the local
\(L^2\) term controls constants. Hence, by Poincar\'e's inequality,
this norm is equivalent to the \(H^1(S^2)\) norm in our frame.
Logarithmic cutoffs at \(P_\infty\) approximate smooth fields in
this norm. Thus \(\mathcal A=H^1(S^2)\) and \(q\) extends to the
spherical Jacobi form. Exponential decay of the \(\psi_j\) gives
a bounded extension of \(\Pi\) to \(\mathcal A\), so \(q\ge0\)
on \(\Pi\mathcal A\) by density.

The nullspace of \(q\) on \(\Pi\mathcal A\) is the full space
\(\mathcal K(Q)\) of spherical Jacobi fields.
For every \(J\in\mathcal K(Q)\),
\(0=q(J,\psi_j)=-\nu_j^2\langle J,\psi_j\rangle\), so \(\Pi J=J\).
Conversely, if \(X\in\Pi\mathcal A\) and \(q(X,X)=0\), polarisation
gives \(q(X,Z)=0\) for \(Z\in\Pi\mathcal A\). Since
\(q(X,\psi_j)=0\) as well, \(X\) solves the Jacobi equation weakly
on the sphere and is smooth by elliptic regularity.

The dilation field \(G=dQ(\Lambda)\notin L^2(dy)\) shows that even
on the strictly positive spectral subspace \(q\) does not control
the Dirichlet integral. Let \(\chi\in C_c^\infty(\mathbb R^2)\)
equal one near the origin and set
\[
 X_R=\mathbf{1}_{(0,\infty)}(H)(\chi_R G),\qquad \chi_R(y)=\chi(y/R).
\]
Since \(G=O(r^{-1})\) and \(\nabla G=O(r^{-2})\), we have
\(\chi_R G\to G\) in \(\mathcal A\). The pairings of \(\chi_R G\)
with the \(\psi_j\) tend to zero by exponential decay and the
orthogonality proved above. The same holds for the translation
fields by the centroid identity and dominated convergence, since
\(|G|\,|Q_i^{(\alpha)}|=O(r^{-3})\). Thus \(\chi_R G-X_R\) tends
to zero in the finite-dimensional nonpositive spectral subspace.
It follows that \(X_R\to G\) in \(\mathcal A\) and hence
\[
 q(X_R,X_R)\longrightarrow0,\qquad
 \|\nabla X_R\|_2\longrightarrow\|\nabla G\|_2>0.
\]

On the sphere \(q\) is a compact perturbation of a coercive form.
By the Fredholm alternative, \(q(X,X)^{1/2}\) is therefore equivalent
to the quotient norm on \(\Pi\mathcal A/\mathcal K(Q)\).
Choose a basis \(J_i\) of \(\mathcal K(Q)\) whose nonzero values
at \(P_\infty\) are linearly independent. Let \(p_i\) be pairings
with smooth compactly supported fields such that
\(p_i(J_j)=\delta_{ij}\). Taking the representative annihilated
by all the \(p_i\) gives
\begin{equation}\label{evo:coerc}
 q(X,X)\gtrsim \Big\|X-\sum_i p_i(X)J_i\Big\|_{\mathcal A}^2,
                         \qquad X\in\Pi\mathcal A .
\end{equation}

Since \(\Pi\) need not commute with dilations, the projected
equations involve the compression
\[
 \Gamma=\Pi\Lambda\Pi,\qquad
 D(\Gamma)=\Pi L^2\cap D(\Lambda),\qquad
 D(\Lambda)=\{X\in L^2:\Lambda X\in L^2\},
\]
where the derivative is taken in the sense of distributions.
The operator \(\Lambda+1\) generates the unitary group
\(X(y)\mapsto e^aX(e^a y)\) on \(L^2\).
As each \(\psi_j\) belongs to \(D(\Lambda)\),
\(\Pi(\Lambda+1)\Pi\) differs from \(\Lambda+1\) by a bounded
skew-adjoint operator of finite rank. Thus \(\Gamma+1\) is
skew-adjoint on \(\Pi L^2\). For the projected equations
\(X_s=Y-b\Gamma X\) and \(Y_s=-H_cX-b(\Gamma+1)Y\) we obtain
\[
 \frac{d}{ds}\big(\|Y\|_2^2+q(X,X)\big)=-2b\,q(X,\Gamma X).
\]
We also use the expression \(\Gamma=\Pi\Lambda\Pi\) on smooth
sections over \(S^2\), including those outside \(L^2(dy)\).
In the coordinate \(v=1/(y_1+iy_2)\) near the pole we have
\(\Lambda=-v\cdot\nabla_v\), and the \(\psi_j\) extend smoothly by zero there.
Thus both \(\Lambda\) and \(\Pi\) preserve smoothness on \(S^2\).

An estimate \(|q(X,\Gamma X)|\lesssim q(X,X)\) for smooth sections
on \(S^2\) with \(\Pi X=X\) would force \(\Gamma\) to preserve
\(\mathcal K(Q)\). Indeed, replacing \(X\) by \(X+\alpha J\)
for \(J\in\mathcal K(Q)\) leaves \(q(X,X)\) unchanged but adds
\(\alpha q(X,\Gamma J)\) to \(q(X,\Gamma X)\).
We therefore seek a bounded operator \(T\) such that
\(\Gamma-T\) preserves \(\mathcal K(Q)\). With \(Z=Y-bTX\), the projected
position equation becomes \(X_s=Z-b(\Gamma-T)X\).

\begin{lemma}\label{evo:align}
There is a bounded operator \(T\) on \(\Pi L^2\), bounded also
on \(\Pi\mathcal A\), such that \(T\) and \([\Gamma,T]\) are
bounded in every \(H^j\). The quadratic form
\(X\mapsto q(X,(\Gamma-T)X)\), initially defined on
\(\Pi C_c^\infty\), extends continuously to \(\Pi\mathcal A\)
and satisfies
\[
        |q(X,(\Gamma-T)X)|\lesssim q(X,X).
\]
\end{lemma}

\begin{proof}
Since \(\Lambda J_i\) may decay only as \(r^{-1}\), the correction
\(\sum_i(\Lambda J_i)p_i\) need not preserve \(L^2(dy)\).
It suffices to arrange \((\Gamma-T)J_i=\delta_iJ_i\) on \(S^2\).
We choose the scalars \(\delta_i\) and a multiplication operator
\(L_0\) so that the remaining finite-rank correction takes values
in \(L^2(dy)\). More precisely, let
\[
 T=\Pi\Big(L_0+\sum_i R_i p_i\Big)\Pi,\qquad
 R_i=(\Lambda-\delta_i)J_i-L_0J_i,
\]
where \(L_0\) is a smooth matrix field on \(S^2\). Since \(\Pi J_i=J_i\)
and \(p_j(J_i)=\delta_{ij}\), the expression \(A=\Gamma-T\)
satisfies \(AJ_i=\delta_iJ_i\) on the sphere.

In the coordinate \(v=v_1+iv_2=1/(y_1+iy_2)\) at \(P_\infty\),
\(R_i\in L^2(dy)\) if and only if \(R_i=O(|v|^2)\).
Since \(\Lambda=-v\cdot\nabla_v\), \(\Lambda+1\) annihilates
linear terms. Thus \(\delta_i=-1\) suffices when \(J_i(P_\infty)=0\),
provided \(L_0(P_\infty)=0\).

Let \(J^0\) have as columns the remaining \(J_i\), for which
we take \(\delta_i=0\). By our choice of basis, \(J^0(P_\infty)\)
has a left inverse \(M\). Taking \(L_0=(\Lambda J^0)M\) gives
\(L_0(P_\infty)=0\) and
\[
 \Lambda J^0-L_0J^0=(\Lambda J^0)(I-MJ^0)=O(|v|^2),
\]
as both factors vanish at the pole. Take \(L_0=0\) if \(J^0\) is empty.

This gives \(R_i,\Lambda R_i\in H^j\) for all \(j\) and hence
the bounds on \(T\). Since \(\Lambda^*=-\Lambda-2\), we can transfer
\(\Lambda\) to the test fields in \(p_i\) and to the \(\psi_j\).
Hence \([\Gamma,T]\) is multiplication by \(\Lambda L_0\)
up to bounded finite-rank terms.

For \(X\in\Pi C_c^\infty\) let \(\xi=X-\sum_i p_i(X)J_i\). Then
\[
 q(X,AX)=q(\xi,A\xi)=q\big(\xi,(\Lambda-L_0)\xi\big),
\]
since \(AJ_i=\delta_iJ_i\), \(p_i(\xi)=0\) and \(q(\xi,\psi_j)=0\).
As \(\xi\) need not lie in \(L^2(dy)\), we work on \(S^2\). For the
componentwise Dirichlet form \(q_0\), conformal invariance gives
\(q_0(\xi,\Lambda\xi)=0\).
The operator associated with \(q-q_0\) has order at most one,
so \(|q(\xi,\Lambda\xi)|\lesssim\|\xi\|_{H^1(S^2)}^2\).
Since \(L_0\) is smooth, \(|q(X,AX)|\lesssim\|\xi\|_{\mathcal A}^2
\lesssim q(X,X)\) by \eqref{evo:coerc}. Polarisation and density
give the extension.
\end{proof}

\subsection{A polynomial bound for the linear propagator}
We first omit \(\mathcal B\). With \(\beta=-b\) and sources
\(F_1,F_2\), the projected linear system on \(\Pi L^2\) is
\begin{align}
 X_s&=Y+\beta\Gamma X+F_1,\nonumber\\
 Y_s&=-H_cX+\beta(\Gamma+1)Y+F_2.             \label{evo:linear}
\end{align}
For \(0\ne J\in\ker H_c\), the solution \(X(s)=sJ\) of
\(X_{ss}+H_cX=0\) satisfies \(b\|X\|_2\sim\|X_s\|_2\), since
\(b\sim s^{-1}\). To see how this scale enters the energy
estimate, let \(h=h(s)>0\) and consider
\(E_h=\|Y\|_2^2+q(X,X)+h^2\|X\|_2^2\).
Differentiating the last term gives a cross term
\(2h^2\langle X,Y\rangle\). When we restore \(\mathcal B\),
the term \(CX\) contributes \(2\langle CX,Y\rangle\).
By Cauchy's inequality and \eqref{evo:coeff},
\[
 2h^2|\langle X,Y\rangle|\le hE_h,\qquad
 2|\langle CX,Y\rangle|\lesssim \frac{b^2}{h}E_h.
\]
We take \(h=b\) to make both contributions \(O(bE_h)\).
Since \(|b_s|\lesssim b^2\), the term \(2bb_s\|X\|_2^2\)
satisfies the same bound.

To estimate higher derivatives we use \(D_m=(1+H_c)^m\), which
commutes with \(H_c\). For \(m=0,1,\ldots\), define
\begin{equation}\label{evo:norm}
 \|(X,Y)\|_{m,s}^2=
       \|D_mY\|_2^2+q(D_mX,D_mX)+b^2\|D_mX\|_2^2 .
\end{equation}
At spectral parameter \(\mu\) the weight on \(X\) is
\((\mu+b^2)(1+\mu)^{2m}\), comparable to \(b^2\) for
\(0\le\mu\le b^2\). For the sources we use the equivalent norm
\[
 L_{m,s}(F_1,F_2)=
 \|H_c^{1/2}D_mF_1\|_2+b\|D_mF_1\|_2+\|D_mF_2\|_2 .
\]

\begin{lemma}\label{evo:poly}
For each \(m\), the homogeneous propagator of \eqref{evo:linear}
from \(\sigma\) to \(s\), \(\sigma\ge s\gg1\), has norm at most
\(C_m(\sigma/s)^{\gamma_m}\) from \(\|\cdot\|_{m,\sigma}\) to
\(\|\cdot\|_{m,s}\), for some \(C_m,\gamma_m>0\). The integrand in
Duhamel's formula is bounded in \(\|\cdot\|_{m,s}\) by
\(C_m(\sigma/s)^{\gamma_m}L_{m,\sigma}(F_1,F_2)\).
Both bounds hold also with \(\Pi\mathcal B(X,Y)\) added to the
second equation.
\end{lemma}

\begin{proof}
We take \(F_1=F_2=0\) in \eqref{evo:linear} and include
\(\Pi\mathcal B(X,Y)\) in the second equation, allowing
\(\mathcal B=0\). On compact \(s\)-intervals, \eqref{evo:norm}
is equivalent to the \(H^{2m+1}\times H^{2m}\) norm.
To construct the propagator we first solve on the full space.
Replace \(H_c\) by \(H\) and extend \(\Gamma\) and \(\Gamma+1\)
by zero on the negative spectral subspace. On \(D(\Lambda)\)
these extensions are \(\Pi\Lambda\Pi\) and \(\Pi(\Lambda+1)\Pi\),
respectively. With \(P_-=I-\Pi\), we have
\[
 \Pi\Lambda\Pi-\Lambda=-P_-\Lambda-\Lambda P_-+P_-\Lambda P_- .
\]
Since \(\Lambda^*\psi_j=-(\Lambda+2)\psi_j\), each term on the right
extends to a bounded finite-rank operator with a smooth exponentially
decaying kernel. For \(\Pi(\Lambda+1)\Pi-(\Lambda+1)\) there is
the additional term \(-P_-\).

At fixed \(x=\lambda y\), \(\partial_s+b\Lambda\) is differentiation
in \(s\), so the principal part is \(X_s=Y\), \(Y_s=\lambda^2\Delta_x X\).
On each compact \(s\)-interval \(\lambda\) is bounded away from zero
and the remaining terms are bounded on
\(H^{2m+1}\times H^{2m}\). Thus the usual wave energy estimate and
Duhamel's formula give a strongly continuous propagator.
Applying \(I-\Pi\) to the equations gives a homogeneous system
for the negative modes, so data in the range of \(\Pi\) remain there.

For data in \((\Pi C_c^\infty)^2\) the solutions and all their
spatial derivatives decay rapidly. Indeed, the same estimates
hold with any weight \((1+|x|^2)^{a/2}\), \(a\ge0\), since commuting
the weight through the Laplacian costs only one derivative and
the finite-rank terms preserve these weighted spaces.

With \(T\) as in Lemma~\ref{evo:align}, let \(Z=Y+\beta TX\),
\(A=\Gamma-T\) and \(K=\Gamma+1+T\). For \(D=D_m\), ellipticity
gives \(\|Dg\|_2\asymp_m\|g\|_{H^{2m}}\) on \(\Pi H^{2m}\).
Since \(T\) is bounded in \(H^{2m}\) and \(|\beta|=b\), we have
\[
 E:=\|DZ\|_2^2+q(DX,DX)+b^2\|DX\|_2^2
       \asymp_m\|(X,Y)\|_{m,s}^2.
\]
Commuting \(D\) through the equations for \(X,Z\) gives
\begin{align*}
 (DX)_s&=DZ+\beta A DX+\beta[D,A]X,\\
 (DZ)_s&=-H_cDX+\beta K DZ+\beta[D,K]Z
                       +D\big(\mathcal R X+\Pi\mathcal B(X,Y)\big),
\end{align*}
where \(\mathcal R=\beta_s T+\beta^2([T,\Gamma]-T-T^2)\).
Although \(Z\) need not decay rapidly, \(DZ\) belongs to the domain
of \(\Gamma\) since \(R_i,\Lambda R_i\in H^j\) for every \(j\).

Let \(\widetilde D\) denote the differential expression \((1+H)^m\).
Since \([D,\Gamma]=\Pi[\widetilde D,\Lambda]\Pi\) and
\([\widetilde D,\Lambda]\) has order at most \(2m\) with bounded
coefficients, the bounds on \(T\) and \([\Gamma,T]\) give
\[
 \|[D,A]g\|_2+\|[D,K]g\|_2\lesssim_m\|Dg\|_2,\qquad
 \|D\mathcal R X\|_2\lesssim_m b^2\|DX\|_2.
\]
On differentiating \(E\), the terms involving \(q(DX,DZ)\) cancel.
Skew-adjointness of \(\Gamma+1\) gives
\(\langle DZ,K DZ\rangle=\langle DZ,T DZ\rangle\) and
\(\langle DX,\Gamma DX\rangle=-\|DX\|_2^2\).
Hence the first equation and \(|b_s|\lesssim b^2\) give
\(\big|(b^2\|DX\|_2^2)_s\big|\lesssim_m bE\).
By smooth truncation followed by projection, Lemma~\ref{evo:align}
applies to \(q(DX,A DX)\). Hence
\[
 |E_s|\lesssim_m bE+b|q(DX,[D,A]X)|
                  +E^{1/2}\|\mathcal B(X,Y)\|_{H^{2m}}.
\]

For \(m\ge1\) the difficulty is to estimate \(q(DX,[D,A]X)\).
Bounding \(\|[D,A]X\|_{H^1}\) by a multiple of
\(\|X\|_{H^{2m+1}}\) would cost a factor of \(b^{-1}\) at zero
energy. We can avoid this loss since the commutator vanishes
on the spherical Jacobi fields before projection. Indeed, let
\[
 \xi=X-\sum_i p_i(X)J_i,\qquad
 \widetilde A=\Lambda-L_0-\sum_i R_i p_i .
\]
Both expressions \(\widetilde D\) and \(\widetilde A\) act on smooth
sections over \(S^2\), since \(H=e^{2\omega_0}H_{S^2}\) and
\(e^{2\omega_0}\) vanishes to fourth order at the pole.
As \(HJ_i=0\) and \(\widetilde A J_i=\delta_iJ_i\), we have
\(\widetilde D J_i=J_i\) and hence
\([\widetilde D,\widetilde A]J_i=0\), even when \(J_i\notin L^2(dy)\).
Using \(A=\Pi\widetilde A\Pi\), \([\widetilde D,\Pi]=0\)
and \(p_i(\xi)=0\), we obtain
\begin{equation*}
 [D,A]X=\Pi[\widetilde D,\widetilde A]X
       =\Pi[\widetilde D,\widetilde A]\xi
       =\Pi\Big([\widetilde D,\Lambda-L_0]\xi
                      +\sum_i R_i p_i(\widetilde D\xi)\Big).
\end{equation*}

We claim that
\[
 \|\xi\|_{\mathcal A}+\|\nabla\xi\|_{H^{2m}}
 \lesssim_m q(DX,DX)^{1/2}.
\]
The first bound follows from \eqref{evo:coerc} and
\(q(X,X)\le q(DX,DX)\). Since \(H\xi=H_cX\), ellipticity and
the spectral theorem give, for \(m\ge1\),
\[
 \|H\xi\|_{H^{2m-1}}\lesssim_m
 \|(1+H_c)^{m-1/2}H_cX\|_2\le\|H_c^{1/2}DX\|_2.
\]
Stereographic projection gives
\(\|\varpi^{-2}\xi\|_2\lesssim\|\xi\|_{\mathcal A}\). Thus, for \(0\le j<2m\), the identity
\(-\Delta\xi=H\xi-A_i\partial_i\xi-V\xi\) gives
\[
 \|\nabla\xi\|_{H^{j+1}}\lesssim_j
 \|H\xi\|_{H^j}+\|\nabla\xi\|_{H^j}+\|\varpi^{-2}\xi\|_2 .
\]
Iteration proves the claim, which also holds for \(m=0\) by
\eqref{evo:coerc}.

The commutator \([\widetilde D,\Lambda-L_0]\) has order at most
\(2m\) with bounded coefficients and derivatives. As \(\xi\) need
not lie in \(L^2(dy)\), we use the fact that the zeroth-order
coefficient and its gradient are \(O(\varpi^{-2})\).
Indeed, \([(1-\Delta)^m,\Lambda]\) has no zeroth-order term,
\(\nabla L_0=O(\varpi^{-2})\) and the coefficients of
\(\widetilde D-(1-\Delta)^m\) are \(O(\varpi^{-3})\), with
corresponding derivative bounds. In \(p_i(\widetilde D\xi)\) we transfer
\(\widetilde D\) to the compactly supported test field. Hence
\[
 \|[D,A]X\|_{H^1}\lesssim_m
 \|\nabla\xi\|_{H^{2m}}+\|\xi\|_{\mathcal A}
 \lesssim_m q(DX,DX)^{1/2}.
\]
Cauchy's inequality on \(\Pi\mathcal A\) now gives
\(|q(DX,[D,A]X)|\lesssim_m q(DX,DX)\).

We use the same decomposition of \(X\) in
\(\sum_i B_i\partial_i X\), retaining \(X\) in \(CX\).
By \eqref{evo:coeff},
\[
 \|\mathcal B(X,Y)\|_{H^{2m}}\lesssim_m
 b\big(\|DY\|_2+\|\nabla\xi\|_{H^{2m}}\big)
 +b^2\Big(\|DX\|_2+\sum_i |p_i(X)|\Big).
\]
Since \(|p_i(X)|\lesssim\|X\|_2\le\|DX\|_2\), we obtain
\begin{equation}\label{evo:fullpert}
 \|\mathcal B(X,Y)\|_{H^{2m}}\lesssim_m b\|(X,Y)\|_{m,s}.
\end{equation}
Thus \(|E_s|\lesssim_m bE\). Gronwall's inequality from \(\sigma\)
back to \(s\), with \(\int_s^\sigma b(u)\,du\lesssim\log(\sigma/s)\),
gives the propagator bound, first for smooth data and then by density.
Applying this bound to the source at time \(\sigma\) gives the
estimate for the integrand in Duhamel's formula, since
\(\|(F_1,F_2)\|_{m,\sigma}\le L_{m,\sigma}(F_1,F_2)\).
\end{proof}

\subsection{Coupling to the negative modes}
We now solve the full inhomogeneous linear system with prescribed
decay as \(s\to\infty\). Since \(\Pi\) commutes with \(H\), only
dilation and \(\mathcal B\) couple the two spectral subspaces.
Let \(c=(\Pi X,\Pi Y)\). For \(1\le j\le n_-\), set
\[
 X_j^-=\langle X,\psi_j\rangle,\qquad Y_j^-=\langle Y,\psi_j\rangle,\qquad
 z_{j,\pm}=\tfrac12(X_j^-\pm\nu_j^{-1}Y_j^-).
\]
For the uncoupled system \(X_s=Y\), \(Y_s=-HX\), we have
\((X_j^-)_{ss}=\nu_j^2 X_j^-\).
Thus \(z_+\) and \(z_-\) are the growing and decaying modes,
respectively, with \(\partial_s z_\pm=\pm D_-z_\pm\) and
\(D_-=\operatorname{diag}(\nu_1,\ldots,\nu_{n_-})\).
Let \(X_-=\sum_j X_j^-\psi_j\), \(Y_-=\sum_j Y_j^-\psi_j\) and
\(z=(z_+,z_-)\), with \(|z|=\max(|z_+|,|z_-|)\) using the
Euclidean norm on each vector.

Let \(U_c(s,\sigma)\) be the propagator of Lemma~\ref{evo:poly}
including \(\Pi\mathcal B(\Pi X,\Pi Y)\). With sources \(f_c\)
and \(f_z=(f_{z,+},f_{z,-})\) in these coordinates, the
inhomogeneous term in the equation for \(c\) is \(B_{cz}z+f_c\)
and the negative modes satisfy
\[
 \partial_s z_\pm=\pm D_-z_\pm+h_\pm,\qquad
 h=B_{zc}c+B_{zz}z+f_z .
\]
The operators \(B_{cz},B_{zc},B_{zz}\) due to dilation and
\(\mathcal B\) satisfy
\begin{equation}\label{evo:blocks}
 L_{m,s}(B_{cz}z)\lesssim_m s^{-1}|z|,\qquad
 |B_{zc}c|\lesssim_m\|c\|_{m,s},\qquad
 |B_{zz}z|\lesssim_m s^{-1}|z| .
\end{equation}
Indeed,
\[
 B_{cz}z=\big(-b\Pi\Lambda X_-,
       -b\Pi(\Lambda+1)Y_-+\Pi\mathcal B(X_-,Y_-)\big).
\]
The \(H^\ell\) norms of \(X_-,Y_-\) and their images under \(\Lambda\)
are \(O_\ell(|z|)\) by exponential decay of the \(\psi_j\) and their
derivatives. The bounds on \(B_{cz}\) and \(B_{zz}\) now follow
from \eqref{evo:coeff} and \(b\sim s^{-1}\).

In the reverse direction, \eqref{evo:fullpert} bounds the
contribution of \(\mathcal B\) to \(B_{zc}c\) by
\(C_m b\|c\|_{m,s}\). For \(Z\in D(\Lambda)\), integration by parts
gives \(\langle\Lambda Z,\psi_j\rangle=-\langle Z,(\Lambda+2)\psi_j\rangle\).
We use the right-hand side to define this pairing for all \(Z\in L^2\).
The velocity term is \(O(b\|\Pi Y\|_2)\), whereas for the position
we have
\[
 b|\langle\Lambda\Pi X,\psi_j\rangle|
 \lesssim b\|\Pi X\|_2\le\|c\|_{m,s}.
\]
The norm comparison \(b\|\Pi X\|_2\le\|c\|_{m,s}\) is sharp,
with equality for \(c=(J,0)\), \(J\in\ker H_c\). Thus this estimate
gives no small factor in the bound for \(B_{zc}\).

For \(w=(c,z)\), let \(|w|_{m,s}=\|c\|_{m,s}+|z|\). Given
\(p>\gamma_m\), we seek a continuous function on \([S_0,\infty)\)
with values in \(\Pi H^{2m+1}\times\Pi H^{2m}\times\mathbb R^{2n_-}\)
and finite norm
\[
  \|w\|_{m,p}=\sup_{s\ge S_0}s^p|w(s)|_{m,s}.
\]
We take continuous sources with \(L_{m,s}(f_c)=O(s^{-p-1})\)
and \(|f_z|=O(s^{-p})\).
For fixed \(s\), Lemma~\ref{evo:poly} then gives
\(\|U_c(s,\sigma)c(\sigma)\|_{m,s}=O_s(\sigma^{\gamma_m-p})\to0\)
as \(\sigma\to\infty\). We can thus integrate from infinity for
\(c\), and do so for \(z_+\) to exclude the growing homogeneous
solutions. Those for \(z_-\) decay exponentially, so we prescribe
\(z_-(S_0)=d\) at a large finite time \(S_0\). Variation of
constants gives
\begin{align}
 c(s)&=-\int_s^\infty U_c(s,\sigma)(B_{cz}z+f_c)(\sigma)\,d\sigma,\nonumber\\
 z_+(s)&=-\int_s^\infty e^{-D_-(\sigma-s)}h_+(\sigma)\,d\sigma,\nonumber\\
 z_-(s)&=e^{-D_-(s-S_0)}d+
           \int_{S_0}^s e^{-D_-(s-\sigma)}h_-(\sigma)\,d\sigma .
 \label{evo:inverse}
\end{align}

Suppose \(n_->0\). The bound on \(B_{zc}\) in \eqref{evo:blocks}
gives no small factor. We therefore fix \(c\) and solve first for
\(z\). Then \(B_{zc}c\) is part of the source and the exponential
kernels in \eqref{evo:inverse} preserve its \(O(s^{-p})\) decay.

Let \(\nu_*=\min_j\nu_j\). If \(S_0\ge2p/\nu_*\), both
exponential integral operators have norm at most \(2/\nu_*\), since
\((s/\sigma)^p\le\exp(p(s-\sigma)/S_0)\) for \(S_0\le\sigma\le s\)
and \((s/\sigma)^p\le1\) for \(\sigma\ge s\). The initial term
has norm at most \(S_0^p|d|\). By \eqref{evo:blocks} the term
involving \(B_{zz}\) has operator norm \(O(S_0^{-1})\). Thus for
large \(S_0\) the last two equations determine \(z=z(c)\) uniquely,
with Lipschitz constant independent of \(p\) and \(S_0\) for
fixed \(d\) and sources.

In the first equation of \eqref{evo:inverse} the factor \(s^{-1}\)
in the bound on \(B_{cz}\) compensates for the power of \(s\) lost
on integrating the estimate of Lemma~\ref{evo:poly}. Indeed, if
\(|z(s)|=O(s^{-p})\), then \(L_{m,s}(B_{cz}z)=O(s^{-p-1})\) and
\[
 \int_s^\infty (\sigma/s)^{\gamma_m}\sigma^{-p-1}\,d\sigma
 =\frac{s^{-p}}{p-\gamma_m}.
\]
After substitution of \(z(c)\), the first equation therefore
defines a map of \(c\) with Lipschitz constant at most
\(C_m/(p-\gamma_m)\). Choose \(p\) so that this bound is less than
\(1/2\), then \(S_0\) sufficiently large. For the unique solution
\(w\) the norm \(\|w\|_{m,p}\) is bounded by a constant times
\[
 \sup_{s\ge S_0}s^{p+1}L_{m,s}(f_c(s))
    +\sup_{s\ge S_0}s^p|f_z(s)|+S_0^p|d|.
\]
If \(n_-=0\), only the first integral in \eqref{evo:inverse}
remains, with \(B_{cz}z=0\). The first term in the bound then
suffices for any \(p>\gamma_m\).

The integrals from infinity converge locally uniformly in \(s\).
Indeed, for \(R>s\) the tail of the first integral in
\eqref{evo:inverse} has norm \(O(s^{-\gamma_m}R^{\gamma_m-p})\)
in \(\|\cdot\|_{m,s}\), and the tail for \(z_+\) decays exponentially
in \(R\) on compact intervals. Splitting the integrals at any
finite terminal time and using the propagator identity gives
Duhamel's formula on each compact interval.

\subsection{The nonlinear correction}
Given \(w=(c,z)\), let \(\Phi_d(w)\) be the solution of the
linear problem \eqref{evo:inverse} with \(z_-(S_0)=d\) and
\[
 g=f+\mathcal N(w),\qquad f_c=(0,\Pi g),\qquad
 f_{z,j,\pm}=\pm\langle g,\psi_j\rangle/(2\nu_j).
\]
We seek a fixed point of \(\Phi_d\).

Since \(b^2(1+\mu)\le b^2+\mu\) for \(\mu\ge0\) and \(b\le1\),
the spectral theorem and ellipticity give, for \(m\ge2\),
\[
 b\|X\|_{H^{2m+1}}+\|Y\|_{H^{2m}}\lesssim_m |w|_{m,s}.
\]
Here we used \eqref{evo:norm} on \(\Pi L^2\) and the smoothness
of the finitely many negative eigenfunctions. Since
\(\mathcal N\) vanishes to second order in \(X,\nabla X,Y\),
the Sobolev product and composition estimates give
\[
 \|\mathcal N(w)-\mathcal N(\widetilde w)\|_{H^{2m}}
   \lesssim_m b^{-2}(|w|_{m,s}+|\widetilde w|_{m,s})
                            |w-\widetilde w|_{m,s}
\]
when \(b^{-1}(|w|_{m,s}+|\widetilde w|_{m,s})\) is small.

Take \(m_0=2\), \(d=0\) and \(p>3\) sufficiently large for the
linear estimate at order \(m_0\). On the unit ball in the norm
\(\sup_{s\ge S_0}s^p|w(s)|_{m_0,s}\) we have
\(b^{-1}|w|_{m_0,s}\lesssim s^{1-p}\). In estimating the
Lipschitz constant of \(\Phi_0\) on this ball, we lose two powers
of \(s\) from \(b^{-2}\) and one from the weight \(s^{p+1}\)
on \(f_c\) in the linear estimate. Hence
\[
 \operatorname{Lip}(\Phi_0)\lesssim
 \sup_{s\ge S_0}s^{p+1}b^{-2}s^{-2p}\lesssim S_0^{3-p}.
\]
Since \(p>3\), this bound tends to zero as \(S_0\to\infty\).
By \eqref{evo:defect} so does the norm of \(\Phi_0(0)\).
Thus for large \(S_0\), \(\Phi_0\) is a contraction of the unit
ball into itself. Its fixed point satisfies Duhamel's formula
on each compact interval and hence solves \eqref{evo:system}
on \([S_0,\infty)\).

The lower bound on the decay exponent in the linear estimate
depends on \(m\). To repeat the contraction at order \(m\) with
exponent \(P_m\) on \([S_1,\infty)\), we need
\(S_1^{P_m}|z_-(S_1)|\) to be small. We therefore first improve
the decay at the fixed order \(m_0\).

Since \(|w|_{m_0,s}=O(s^{-p})\), the nonlinear estimate and
\eqref{evo:defect} give
\[
 \|f+\mathcal N(w)\|_{H^{2m_0}}=O(s^{2-2p})=O(s^{-p'-1}),
 \qquad p'=2p-3>p.
\]
We now regard \(g=f+\mathcal N(w)\) as a prescribed source.
For sufficiently large \(S_1\) the linear estimate on
\([S_1,\infty)\) applies with exponent \(p'\). We take
\(d=z_-(S_1)\) from \(w\), since the coupling can generate
a nonzero \(z_-(S_1)\) even though \(z_-(S_0)=0\).
For this linear problem it suffices that \(S_1^{p'}|d|\) be
finite. The solution with exponent \(p'\) belongs to the space
with exponent \(p\), so uniqueness in the latter space shows
that it coincides with \(w\).
Since \(p'-3=2(p-3)\), iteration gives decay of every algebraic
order at \(m_0\).

Now let \(m>m_0\) and choose \(P_m>p\) sufficiently large for
the linear estimate at order \(m\). Again take \(d=z_-(S_1)\)
from \(w\). By the decay just proved, \(S_1^{P_m}|d|\to0\)
as \(S_1\to\infty\). Together with \eqref{evo:defect} this
allows us to repeat the contraction on \([S_1,\infty)\) at
order \(m\) with exponent \(P_m\).
By the spectral theorem, \(\|c\|_{m_0,s}\le\|c\|_{m,s}\) since
\(1+\mu\ge1\) on \(\sigma(H_c)\). As \(P_m>p\), both solutions
lie in the unit ball at order \(m_0\) with exponent \(p\) and
have the same value of \(z_-(S_1)\). Uniqueness at order \(m_0\)
shows that they agree on \([S_1,\infty)\).

On compact intervals of positive physical time the norm at
order \(m_0\) controls \(H^{2m_0+1}\times H^{2m_0}\). Differentiated
energy estimates for the semilinear wave equation propagate the
higher regularity back to \(S_0\), with coefficients controlled
by this lower Sobolev norm. Thus the solution is smooth for
\(t>0\). Since \(P_m\) can be arbitrarily large and \(b\sim s^{-1}\),
we obtain, for all nonnegative integers \(m,L\),
\begin{equation}\label{evo:rapid}
 \|X(s,\cdot)\|_{H^{2m+1}(dy)}+\|Y(s,\cdot)\|_{H^{2m}(dy)}
       =O_{m,L}\big(b(t)^L\big)\qquad(t\downarrow0).
\end{equation}

Since the cutoff in \(f\) equals one for \(|x|\le5t/4\),
\(u(t,x)=F(y,S(t,y)+X(s,y))\) is a wave map there.
By Proposition~\ref{flatprof:profile}, \(S(t,\cdot)\to0\)
in \(C^1_{\mathrm{loc}}\). The same holds for \(X(s,\cdot)\)
by \eqref{evo:rapid} and Sobolev embedding. Since \(F(y,0)=Q(y)\),
we obtain \eqref{evo:limit}.

\subsection{The first singular time}\label{evo:firsttime}
Let \(\pi:N\to N_0\) be the identity if \(k=1\) and projection
onto the first factor if \(k=2\). Then \(\pi\circ u\) is a wave map
on \(|x|\le5t/4\) and \(\pi\circ Q=Q_0\). By \eqref{evo:limit},
\(\pi\circ u\) cannot extend smoothly across the vertex. Thus any smooth extension
of the time-reversed data from \(B_{t_0}\) at \(t=t_0\) has forward
lifespan at most \(t_0\). To obtain equality we must rule out an
earlier singularity outside the cone. We do so by choosing the
extension to have arbitrarily small energy outside \(B_{t_0}\).

Let \(E(Q_0)\) denote the Dirichlet energy of \(Q_0\). The convergence
in \eqref{evo:limit} gives the limiting Dirichlet energy on each
fixed disc in \(y\). We need to estimate both the Dirichlet and
kinetic energies of \(\pi\circ u\) up to \(|x|=6t/5\).

Recall from \eqref{flatprof:scale} that \(\lambda=e^{-1/t}\)
and \(b=\lambda/t^2\). We split the disc \(B_{6t/5}\) at \(|x|=\lambda^{1/4}\),
or \(|y|=R=\lambda^{-3/4}\). We have \(u(t,\lambda y)=F(y,v)\)
with \(v=S+X\). On \(B_R\), with respect to \(dy\),
\eqref{flatprof:innerbounds} gives
\[
 \|S\|_\infty+\|\nabla_y S\|_2+\|\lambda\mathcal D S\|_2
 \lesssim b^2R\log(2+R)=o(1).
\]
Thus \eqref{evo:rapid} and Sobolev embedding give
\(\|v\|_\infty+\|\nabla_y v\|_2+\|Y\|_2=o(1)\) on \(B_R\).

Fix an isometric embedding \(\iota:N_0\to\mathbb R^D\).
Let \(\widehat u=\iota\circ\pi\circ u\) and
\(\Phi(y,v)=\iota(\pi(F(y,v)))\). For small \(v\), \(\Phi\)
is smooth over the compactified plane. Hence, at fixed \(v\),
\(|\partial_y\Phi|+|\partial_y\partial_v\Phi|\lesssim\varpi^{-2}\).
The chain rule gives
\[
 \|\nabla_y[\Phi(\cdot,v)-\Phi(\cdot,0)]\|_2
 \lesssim\|v\|_\infty\|\varpi^{-2}\|_2+\|\nabla_y v\|_2=o(1).
\]
Since \(R\to\infty\), the Dirichlet energy of \(\pi\circ u\) on
\(|x|\le\lambda^{1/4}\) tends to \(E(Q_0)\).

For the kinetic energy, differentiate at fixed \(x\) and then
take \(x=\lambda y\). Since \(\lambda\mathcal D X=-Y\),
\[
 \lambda(\partial_t\widehat u)(t,\lambda y)
 =-b\,y\cdot\partial_y\Phi(y,v)
  +\partial_v\Phi(y,v)(\lambda\mathcal D S-Y).
\]
The second term is \(o(1)\) in \(L^2(B_R,dy)\). Although
\(y\cdot\partial_y\Phi\) may decay only as \(|y|^{-1}\), the
first term has norm \(O(b\sqrt{\log(2+R)})=o(1)\). Since
\(dx=\lambda^2dy\), the kinetic energy on \(|x|\le\lambda^{1/4}\)
tends to zero.

On \(\lambda^{1/4}\le |x|\le6t/5\), the first derivatives of
\(P\) are uniformly bounded by \eqref{flatprof:outerbounds}.
The estimates for \(S\) in the proof of \eqref{evo:coeff} give
\(|\nabla_y S|+|\lambda\mathcal D S|\lesssim\lambda\).
The chain rule and \eqref{evo:rapid} therefore give
\[
 |\partial_{t,x}[\widehat u-\Phi(y,S)]|
 \lesssim\lambda^{-1}(|X|+|\nabla_y X|+|Y|)
 =O(b^2/\lambda)=o(1),
\]
since \(b^2/\lambda=\lambda/t^4\). Thus the energy on this
annulus is \(O(t^2)\). On the inner circle, \(\pi\circ u\)
converges uniformly to \(\pi(p)\) since \(R\to\infty\) and
\(\|v\|_\infty=o(1)\) on \(B_R\). The uniform derivative bound
gives the same convergence throughout the annulus.

Keep the time-reversed data of \(\pi\circ u\) at time \(t\)
on \(|x|\le21t/20\) and take \((\pi(p),0)\) on \(|x|\ge6t/5\).
On the intervening annulus express the data \((\xi,\eta)\) in
normal coordinates at \(\pi(p)\) and replace them by
\((\theta\xi,\theta\eta)\), where \(\theta\) is a smooth cutoff
in \(|x|/t\), equal to one near the inner circle and zero near
the outer circle. The velocity components \(\theta\eta\) refer
to the coordinate basis at \(\theta\xi\). By scaling,
\(\|\nabla\theta\|_2=O(1)\), so
\(\|\xi\nabla\theta\|_2\lesssim\|\xi\|_\infty=o(1)\).
Denote the resulting data by \((u_0^t,u_1^t)\). Since
\(Q_0(y)\to\pi(p)\) as \(|y|\to\infty\), we have proved that
\begin{equation}\label{evo:cutdata}
\begin{gathered}
 E(u_0^t,u_1^t)\longrightarrow E(Q_0),\qquad \|u_1^t\|_2\longrightarrow0,\\
 \sup_{x\in\mathbb R^2}\operatorname{dist}_{N_0}
       \big(u_0^t(x),Q_0(x/\lambda(t))\big)\longrightarrow0
                    \qquad(t\downarrow0).
\end{gathered}
\end{equation}

Fix \(t_0>0\) small and let \(U\) be the wave map with data
\((u_0^{t_0},u_1^{t_0})\) and maximal forward lifespan \(T_+\).
By finite speed of propagation,
\[
 U(\tau,x)=\pi(u(t,x)),\qquad t=t_0-\tau,\quad |x|\le t,\quad
 0\le\tau<\min\{T_+,t_0\}.
\]
If \(T_+>t_0\), taking \(x=\lambda(t)y\) and letting \(t\downarrow0\)
gives \(U(t_0,0)=Q_0(y)\) for every \(y\) by \eqref{evo:limit}.
Thus \(T_+\le t_0\).

Let \(\varepsilon_*>0\) be the small energy threshold for local
regularity \cite[Theorem~1.1 and the discussion following it]{ST}.
Since \(\lambda^{1/4}<t\) for small \(t\), the energy of
\(\pi\circ u\) in \(B_t\) tends to \(E(Q_0)\). Hence, by
\eqref{evo:cutdata} and conservation of energy, for all sufficiently
small \(t_0\) we have
\[
  \frac12\int_{|x|>t_0-\tau}
    \big(|\partial_\tau U|^2+|\nabla_x U|^2\big)\,dx
       <\varepsilon_*/2 \qquad(0\le\tau<T_+).
\]
Suppose, for a contradiction, that \(T_+<t_0\). Then
\(t\ge t_0-T_+>0\), so the first derivatives of \(U\) are
uniformly bounded in \(|x|\le t\). On any disc of radius \(r\)
the portion inside the cone therefore contributes at most \(Cr^2\)
to the energy. Choosing \(r\) so that \(Cr^2<\varepsilon_*/2\)
gives energy less than \(\varepsilon_*\) on every such disc,
uniformly in \(\tau<T_+\). Local regularity and uniqueness now
extend \(U\) for time \(r/2\) from any of these slices. This
contradicts maximality. Hence \(T_+=t_0\), and \(U(t_0-t,x)\)
is the wave map in Theorem~\ref{thm:collapse}.

\section{The energy threshold in each degree}\label{sec:consequences}

\begin{proof}[Proof of Corollary~\ref{cor:degree-energy}]
For \(d\ne0\), the degree formula gives
\begin{equation}\label{eq:area-degree}
 E(u_0,u_1)\ge\int_{\mathbb R^2}|u_0^*dA_g|\ge |d|A .
\end{equation}
Equality would require \(u_1=0\) and \(u_0\) holomorphic or
antiholomorphic, which is impossible since \(u_0\) is constant
near infinity. For \(d=0\), the refined threshold theorem of Lawrie
and Oh \cite[Theorem~1.4]{LO} gives the lower bound \(2A\), since
the least energy of a nonconstant harmonic sphere is \(A\)
\cite[Corollary~2.3]{LO}.

For the upper bounds we first construct degree-one data which
lead to finite-time blow-up and satisfy
\begin{equation}\label{eq:unitcap}
                   E\longrightarrow A,\qquad \|u_1\|_2\longrightarrow0 .
\end{equation}
We shall use the second limit to cancel the momentum.

By uniformisation there is an orientation-preserving conformal
diffeomorphism \(Q_0:S^2\to(S^2,g)\). As in the proof of
Theorem~\ref{thm:classification}, \(Q_0\) satisfies \eqref{eq:pole-condition}
at every pole. Take \((u_0,u_1)=(u_0^t,u_1^t)\) in \eqref{evo:cutdata}.
Since \(E(Q_0)=A\), the two limits in \eqref{eq:unitcap} follow.
Moreover, \(u_0\) is uniformly close to \(Q_0(x/\lambda(t))\)
on the compactified plane. For sufficiently small \(t\) the unique
shortest geodesics joining corresponding points give a homotopy,
so \(u_0\) has degree one. By Section~\ref{evo:firsttime} the
maximal forward lifespan of these data is \(t\).

By \eqref{eq:unitcap}, \(|\mathcal P|\le\|du_0\|_2\|u_1\|_2=o(1)\).
Let \(p=Q_0(P_\infty)\). Suppose \(a=-\mathcal P\ne0\) and let
\(e=a/|a|\). In a disc contained in \(|x|>6t/5\), choose a smooth
compactly supported function \(w\), radial about the centre, with
\(\tfrac12\int|\nabla w|^2=|a|\). By radial symmetry,
\(\int\partial_i w\,\partial_j w=|a|\delta_{ij}\).
On this disc take position \(\gamma(w)\) and velocity
\(-(e\cdot\nabla w)\gamma'(w)\), where \(\gamma\) is a unit-speed
geodesic with \(\gamma(0)=p\). These data contribute
momentum \(|a|e=a\) and energy \(3|a|/2=o(1)\).
The homotopy \(\gamma(\sigma w)\), \(0\le\sigma\le1\), preserves
the degree.

We now have degree-one data of zero momentum with energies
\(E_n\to A\). As in the round-sphere construction of C\^ote,
Kenig, Lawrie and Schlag \cite[\S3.1]{CKLS}, we can change
the degree outside the base of the cone. For \(d>0\) take
\(d\) translates in disjoint discs. Reflection in the domain
gives the negative degrees. For \(d=0\) take one copy and its
reflection. The data agree with \((p,0)\) outside their
discs, so the degrees and energies add and the momentum remains
zero. Finite propagation ensures that the solution in each
cone is unaffected by the modifications outside its base.
The energies are \(|d|E_n\) for \(d\ne0\) and \(2E_n\) for \(d=0\).
Letting \(n\to\infty\) proves both assertions, since the lower
bounds hold for arbitrary momentum.
\end{proof}

\small
\subsection*{AI declaration}
I developed the overall strategy of separating the analytic construction
from the geometric problem of finding a suitable harmonic sphere, as well as the framework of matched inner and outer expansions and the spectral approach to correcting the approximate solution. The
compatibility conditions for the first Jacobi equation $HU=G$ motivated
my introduction of \eqref{eq:pole-condition} and the centroid
normalisation. The energy estimates in Section~\ref{evo:section},
however, require control of all the Jacobi fields on the sphere,
including those outside $L^2(\mathbb{R}^2)$. This led me to introduce
the modified velocity in Lemma~\ref{evo:align}.

I consulted ChatGPT (versions 5.6 and 6, Pro mode), which suggested
applying Courant's nodal domain theorem to the normal component of
a Jacobi field (used in Proposition~\ref{geo:jets}) and drew my attention
to White's bumpy metrics theorem (used in Lemma~\ref{lem:hd-choose}).
I realised that, for the geometric reduction in dimension three, it
would suffice to find a suitable minimal sphere in a finite cover.
In the aspherical case of Proposition~\ref{geo:reduction}, I developed
a boundary flow argument incorporating ChatGPT's suggestion to use
two disjoint lifts of the harmonic sphere as stationary barriers.
I then used area minimisation outside a slightly enlarged ball to
obtain stability. I subsequently observed that the argument applies
to any nonzero compactly supported stationary two-varifold on the
universal cover, yielding Corollary~\ref{cor:planes} by Hahn--Banach
separation.

Having reduced the matching problem in Lemma~\ref{flatprof:exterior}
to cancelling successive harmonic terms in a Taylor expansion, I used
ChatGPT's suggestion of taking angular Fourier modes of plane waves
to construct the series in \eqref{flatprof:harmonic}, for which I
established convergence and the required estimates.

I independently verified all mathematical arguments arising from these
discussions and wrote the mathematical exposition myself. I take full
responsibility for the contents of the paper, including the correctness
of the arguments and the accuracy of the references.

\end{document}